\documentclass[11pt]{amsart}
\usepackage{esint,booktabs,geometry}
\usepackage[hidelinks]{hyperref}
\hypersetup{
 pdftitle={Boundedness in 2D Keller--Segel--Navier--Stokes systems with tensor-valued sensitivity},
 pdfauthor={Jaewook Ahn and Sukjung Hwang},
 pdfsubject={2020 Mathematics Subject Classification: 35K55, 35B45, 35Q30, 35Q92},
 pdfkeywords={chemotaxis, Keller-Segel-Navier-Stokes system, tensor sensitivity, uniform boundedness}
}
\newtheorem{theorem}{Theorem}[section]
\newtheorem{lemma}[theorem]{Lemma}
\newtheorem{remark}[theorem]{Remark}
\numberwithin{equation}{section}
\allowdisplaybreaks[2]

\title[Boundedness in 2D Keller--Segel--Navier--Stokes]{Boundedness in 2D Keller--Segel--Navier--Stokes systems \\ with tensor-valued sensitivity}
\author[J. Ahn]{Jaewook Ahn}
\address{J. Ahn: Department of Mathematics, Dongguk University, Seoul 04620, Republic of Korea}
\email{jaewookahn@dgu.ac.kr}

\author[S. Hwang]{Sukjung Hwang}
\address{S. Hwang: Department of Mathematics Education, Chungbuk National University, Cheongju 28644, Republic of Korea}
\email{sukjungh@cbnu.ac.kr}

\thanks{J.~Ahn is partially supported by the National Research Foundation of Korea (NRF) grants RS-2024-00336346 and RS-2025-24523482.
S.~Hwang is partially supported by the National Research Foundation of Korea (NRF) grant RS-2025-23324098.}

\makeatletter
\@namedef{subjclassname@2020}{\textup{2020} Mathematics Subject Classification}
\makeatother

\begin{document}
\begin{abstract}
We study a parabolic--elliptic Keller--Segel--Navier--Stokes system in a smooth bounded planar domain. The cells drive the fluid through buoyancy. We assume that the norm of the sensitivity tensor is bounded by a continuous function of the signal concentration that tends to zero at infinity. For all admissible initial data, we prove that the system has a unique global classical solution that is uniformly bounded in time.
\end{abstract}
\maketitle

\section{Introduction}\label{section:intro}

The form of the chemotactic sensitivity influences whether solutions of Keller--Segel systems remain bounded or blow up.
Following the work of Keller and Segel~\cite{KellerSegel1970}, the classical model has been studied in the form
\[
 n_t=\Delta n-\nabla\cdot\left(n\nabla\chi(c)\right),
 \quad
 c_t=\Delta c-c+n,
\]
and in its parabolic--elliptic form, in which $0=\Delta c-c+n$. The linear choice $\chi(c)=\chi_0c$, $\chi_0>0$, gives the constant sensitivity $\chi'\equiv\chi_0$.
A notable feature of this system is the possibility of finite-time blow-up.
In bounded planar domains, solutions remain global and bounded whenever the initial mass $\int_\Omega n_0\,dx$ lies below an explicit threshold~\cite{NagaiSenbaYoshida1997}, whereas blow-up may occur if the mass exceeds a critical value~\cite{HerreroVelazquez1997,HorstmannWang2001,JagerLuckhaus1992,Nagai1995,Nagai2001,SenbaSuzuki2001}, and in higher dimensions singularities may form even for arbitrarily small initial mass~\cite{HerreroMedinaVelazquez1997,Nagai2000,Winkler2013}.

A fundamentally different picture emerges when the sensitivity $\chi'(c)$ depends on the signal concentration and decays at large values of $c$, as in the logarithmic case $\chi(c)=\chi_0\ln c$ related to the Weber--Fechner law of stimulus perception.
For the parabolic--elliptic system with this choice in bounded domains $\Omega\subset\mathbb R^N$, Nagai and Senba~\cite{NagaiSenba1998} showed that radially symmetric solutions are global and bounded when $N=2$, whereas some radial solutions blow up in finite time when $N\ge3$ and $\chi_0>\frac{2N}{N-2}$.
Without symmetry assumptions, global solvability for small $\chi_0$ was obtained by Biler~\cite{Biler1999}, and Fujie, Winkler and Yokota~\cite{FujieWinklerYokota2015} established global existence and uniform boundedness of classical solutions under the condition $\chi_0<\frac2N$.
In the planar case, any such smallness condition was removed by Fujie and Senba~\cite{FujieSenba}: according to \cite[Theorem 1.1]{FujieSenba}, all solutions of the parabolic--elliptic system in smoothly bounded domains $\Omega\subset\mathbb R^2$ are global and bounded whenever $\chi\in C^{2+\vartheta}_{\rm loc}((0,\infty))$ for some $\vartheta\in(0,1)$ is such that $\chi'(s)>0$ for all $s>0$ and $\chi'(s)\to0$ as $s\to\infty$.
In the fully parabolic case with logarithmic sensitivity, global classical solutions were constructed by Winkler~\cite{Winkler2011} for $\chi_0<\sqrt{2/N}$, their boundedness was shown by Fujie~\cite{Fujie2015}, and in two dimensions Lankeit~\cite{Lankeit2016} extended this to a range of $\chi_0$ slightly exceeding $1$.
For larger values of $\chi_0$, global solutions to parabolic--elliptic and fully parabolic logarithmic systems are available within various generalized frameworks~\cite{Black2020,LankeitWinkler2017,StinnerWinkler2011}.
For general sensitivity functions, Fujie and Senba obtained global existence and boundedness of radial solutions to the fully parabolic system in two dimensions provided that the signal relaxes sufficiently fast~\cite{FujieSenba2016radial}, and subsequently proposed a sufficient condition on the sensitivity function that ensures boundedness in higher-dimensional parabolic--parabolic settings~\cite{FujieSenba2018}; boundedness results for sensitivities with stronger algebraic decay, prototypically $\chi'(s)\le\chi_0(1+as)^{-k}$ with $k>1$, can be found in~\cite{MizukamiYokota2017,Winkler2010MN}.
Regarding the large-time behavior, Ahn, Kang and Lee~\cite{AhnKangLee2019} established eventual smoothness and exponential stabilization of global weak solutions to the parabolic--elliptic system with logarithmic sensitivity in three and four dimensions.

Blow-up can also be suppressed by a saturation of the sensitivity at large cell densities.
For fully parabolic systems with chemotactic flux $nS(n)\nabla c$, Horstmann and Winkler~\cite{HorstmannWinkler2005} showed that all solutions are global and bounded if $S(n)\le C(1+n)^{-\alpha}$ with some $\alpha>1-\frac2N$, whereas unbounded solutions were found in balls when $S(n)\ge Kn^{-\alpha}$ for large $n$ with some $K>0$ and $\alpha<1-\frac2N$~\cite{HorstmannWinkler2005,Winkler2010VF}; in particular, in two dimensions any algebraic saturation rules out blow-up.
Moreover, in realistic biological environments such as complex extracellular matrices or fluids, cell movement is often anisotropic and may involve rotational flux components, which necessitates modeling the chemotactic sensitivity as a tensor rather than a scalar~\cite{BellomoEtAl2015,XueOthmer2009}.
When the sensitivity $S$ is tensor-valued, a key mathematical difficulty arises from the loss of the cancellation and energy structures on which the analysis of scalar systems frequently relies~\cite{Winkler2015}.

When the cells and the signal are additionally transported by an incompressible fluid, which in turn is driven by the cells through buoyant forces, the picture becomes considerably less complete.
For the two-dimensional Keller--Segel--Navier--Stokes system with constant sensitivity in bounded domains, Winkler~\cite{Winkler2020} established global boundedness of small-mass solutions, and a characterization of possible blow-up behavior was given in~\cite{WangWinkler2024}.
For a parabolic--elliptic Keller--Segel system with a prescribed tangential fluid field in bounded planar domains, it was shown in~\cite{Winkler2020Acta} that global classical solutions exist whenever $\int_\Omega n_0\,dx<4\pi$, whereas for each $m>4\pi$ some solutions with mass $m$ blow up in finite time, provided that $\partial\Omega$ contains a line segment; thus, fluid interaction of this type does not affect the critical mass.
The parabolic--elliptic--fluid coupling considered in the present paper was justified as a fast signal diffusion limit of fully parabolic Keller--Segel(--Navier)--Stokes systems in~\cite{LiXiangZhou,WangWinklerXiang2019}.
In the whole plane, on tori and in infinite channels, suitable flows may even exert a regularizing influence: sufficiently strong mixing or shear flows suppress chemotactic blow-up~\cite{BedrossianHe2017,He2023,KiselevXu2016,ZengZhangZi2021}, a Patlak--Keller--Segel--Navier--Stokes system with dissipative free energy admits global classical solutions in $\mathbb R^2$ whenever the mass is less than $8\pi$~\cite{GongHe2021}, and a buoyancy-driven coupling via Darcy's law prevents singularity formation altogether~\cite{HuKiselevYao2025}.
On the other hand, finite-time blow-up has been detected in the three-dimensional Keller--Segel--Navier--Stokes system with buoyancy in $\mathbb R^3$~\cite{LiZhou2025}, as well as in two-dimensional Keller--Segel systems coupled to a bipolar source and sink flow~\cite{SekiShibataSugiyama2026}.
Alternatively, blow-up in Keller--Segel--(Navier--)Stokes systems with constant sensitivity can be prevented by quadratic degradation in the cell equation~\cite{TaoWinkler2016,ZhengKe2025}.

For fluid-coupled Keller--Segel systems with tensor-valued sensitivities, global bounded classical solutions were obtained by Cao and Lankeit~\cite{CaoLankeit2016} in a three-dimensional chemotaxis--Navier--Stokes system under a small-data assumption.
For large data, the available results mostly rely on a saturation condition of the form $|S(x,n,c)|\le C_S(1+n)^{-\alpha}$.
In the fully parabolic Keller--Segel--Stokes system, Wang and Xiang~\cite{WangXiang2015,WangXiang2016} established global existence and boundedness in two ($\alpha>0$) and three ($\alpha>\frac12$) dimensions, and Winkler~\cite{Winkler2018} relaxed the latter condition to $\alpha>\frac13$.
For the full Navier--Stokes coupling in two dimensions, global bounded classical solutions were constructed for arbitrary $\alpha>0$ in convex domains~\cite{WangWinklerXiang2018} and in general smoothly bounded domains~\cite{LiZheng2022}, and for scalar sensitivities the mere decay $S(n)\to0$ as $n\to\infty$ was shown to be sufficient~\cite{WinklerYokota2023}; in three dimensions, global weak solutions were obtained in~\cite{KeZheng2019,LiuWang2017JDE}.
For parabolic--elliptic variants involving an advected elliptic signal equation, global classical solutions to the two-dimensional Navier--Stokes system exist if $|S(x,\rho,s)|\le s_0(1+\rho)^{-\kappa}$ with some $s_0>0$ and $\kappa>0$~\cite[Lemma 3.9]{LiXiangZhou}, solutions are bounded if $S=S(\rho)$ is scalar with $S(\rho)\to0$ as $\rho\to\infty$~\cite{Le2026}, and a related Stokes system with scalar algebraically saturating sensitivity was studied in~\cite{Zheng2021}.

By contrast, comparatively little is known about fluid-coupled systems in which the sensitivity decays with respect to the signal only.
In the fully parabolic setting, Liu and Wang~\cite{LiuWang2017JMAA} obtained global bounded classical solutions for scalar signal-dependent sensitivities generalizing the prototype $\chi_0(1+\mu c)^{-2}$, with Navier--Stokes coupling in two and Stokes coupling in three dimensions.
For the logarithmic case $S=\frac{\chi_0}cI$, Black, Lankeit and Mizukami~\cite{BlackLankeitMizukami} proved global existence of classical solutions if $0<\chi_0<\sqrt{2/N}$, again for the Navier--Stokes system when $N=2$ and for the Stokes system when $N=3$; in two dimensions, Liu~\cite{Liu2023} extended this to $\chi_0<\chi_*$ with some $\chi_*>1$, and moreover constructed global generalized solutions for all $\chi_0>0$ (see also~\cite{BlackLankeitMizukami2019}).
In the parabolic--elliptic setting, the authors~\cite{AhnHwang} recently established global existence and boundedness in the two-dimensional Keller--Segel--Navier--Stokes system for tensor-valued sensitivities satisfying
\[
 |S(x,\rho,s)|\le s_0(s_1+s)^{-\gamma}
\]
with some $s_0>0$, $s_1>0$ and $\gamma>\frac12$, whereas in the fluid-free case all $\gamma>0$ and $s_1\ge0$ were admitted there.

We note, however, that to the best of our knowledge all the above results on classical solvability and boundedness in fluid-coupled systems with signal-dependent sensitivities are restricted either to small chemotactic coefficients or to sensitivities with a specific algebraic decay, and that criteria based on density-dependent saturation are not applicable to such sensitivities, as the elliptic signal equation provides no pointwise bound of the form $c\ge Cn$.
In particular, the following question, which was answered in the affirmative by Fujie and Senba~\cite{FujieSenba} for the fluid-free scalar parabolic--elliptic system in planar domains, seems to have remained open in the presence of fluid interaction:
\emph{Can a mere decay of chemotactic sensitivities at large signal concentrations rule out the occurrence of singularities in two-dimensional Keller--Segel--Navier--Stokes systems, even when this decay is not required to follow any prescribed rate, and even when no smallness condition on the initial data is imposed?}

We show that this criterion extends to tensor-valued sensitivities when both the cells and the signal are transported by an incompressible fluid governed by the full Navier--Stokes equations.
Specifically, we shall consider the initial-boundary value problem
\begin{equation}\label{system}
 \left\{ \begin{array}{ll}
 n_t+u\cdot\nabla n=\Delta n-\nabla\cdot\left(nS(x,n,c)\nabla c\right),
 \quad & x\in\Omega,\ t>0,\\[1mm]
 u\cdot\nabla c=\Delta c-c+n,
 \quad & x\in\Omega,\ t>0,\\[1mm]
 u_t+(u\cdot\nabla)u=\Delta u-\nabla P+n\nabla\Phi,
 \quad \nabla\cdot u=0,
 \quad & x\in\Omega,\ t>0,\\[1mm]
 \left(\nabla n-nS(x,n,c)\nabla c\right)\cdot\nu=0,
 \quad \nabla c\cdot\nu=0,
 \quad u=0,
 \quad & x\in\partial\Omega,\ t>0,\\[1mm]
 n(x,0)=n_0(x),
 \quad u(x,0)=u_0(x),
 \quad & x\in\Omega,
 \end{array} \right.
\end{equation}
in a bounded domain $\Omega\subset\mathbb R^2$ with smooth boundary, where $\nu$ denotes the outward unit normal vector field on $\partial\Omega$.
Here $n=n(x,t)$, $c=c(x,t)$, $u=u(x,t)$ and $P=P(x,t)$ represent the cell density, the signal concentration, the fluid velocity and the associated pressure, respectively, and $\Phi=\Phi(x)$ is a given gravitational potential.
No initial datum is prescribed for $c$, because the second equation in \eqref{system} is elliptic.

Let $L^2_\sigma(\Omega)$ be the $L^2$ closure of smooth compactly supported divergence-free vector fields in $\Omega$, and let $A$ be the Dirichlet Stokes operator on this space. We assume that
\begin{equation}\label{data}
 \Phi\in C^2(\overline\Omega),
 \quad
 0\le n_0\in W^{1,\infty}(\Omega) \text{ with } n_0\not\equiv0,
 \quad
 u_0\in D(A^\alpha) \text{ for some } \alpha\in\left(\tfrac12,1\right),
\end{equation}
and we let
\[
M:=\int_\Omega n_0\,dx.
\]
As for the sensitivity tensor $S=(S_{ij})_{i,j\in\{1,2\}}$, we assume that
\begin{equation}\label{S-reg}
 S_{ij}\in C^2\left(\overline\Omega\times[0,\infty)\times(0,\infty)\right),
 \quad\text{for all } i,j\in\{1,2\},
\end{equation}
and that with some $\chi\in C^1((0,\infty))$ we have
\begin{equation}\label{signal-hyp}
 |S(x,\rho,s)|\le\chi'(s),
 \quad\text{for all } x\in\overline\Omega,\ \rho\ge0 \text{ and } s>0,
 \quad\text{and}\quad
 \chi'(s)\to0 \quad\text{as } s\to\infty.
\end{equation}
Here and throughout, for $B\in\mathbb R^{2\times2}$ we let $|B|:=\max\{|B\xi|\,|\,\xi\in\mathbb R^2,\ |\xi|=1\}$ denote the spectral norm of $B$, so that $|B\xi|\le|B||\xi|$ for all $\xi\in\mathbb R^2$.
The key novelty of this work lies in the fact that beyond \eqref{signal-hyp}, neither a decay rate nor any monotonicity, positivity or scalar structure of the sensitivity is required.
Our main result asserts that within this framework, global classical solutions exist and remain bounded, irrespective of the size of the initial data and of the speed at which $\chi'$ decays.

\begin{theorem}\label{theorem:extension}
 Let $\Omega\subset\mathbb R^2$ be a bounded domain with smooth boundary, and assume that $\Phi$, $n_0$, $u_0$ and $S$ satisfy \eqref{data}, \eqref{S-reg} and \eqref{signal-hyp} with some $\chi\in C^1((0,\infty))$.
 Then there exist functions
 \[
  \left\{ \begin{array}{l}
  n\in C^0\left([0,\infty);C^0(\overline\Omega)\right)\cap C^{2,1}\left(\overline\Omega\times(0,\infty)\right),\\[1mm]
  c\in C^{2,0}\left(\overline\Omega\times(0,\infty)\right),\\[1mm]
  u\in C^0\left([0,\infty);D(A^\alpha)\right)\cap C^{2,1}\left(\overline\Omega\times(0,\infty);\mathbb R^2\right),
  \quad\text{and}\\[1mm]
  P\in C^{1,0}\left(\overline\Omega\times(0,\infty)\right)
  \end{array} \right.
 \]
 such that $n\ge0$ and $c>0$ in $\overline\Omega\times(0,\infty)$, and that $(n,c,u,P)$ solves \eqref{system} in the classical sense.
 This solution is unique up to addition of functions of $t$ to $P$.
 Moreover, there exists $C>0$ such that
 \begin{equation}\label{main-bound}
  \|n(\cdot,t)\|_{L^\infty(\Omega)}
  +\|c(\cdot,t)\|_{W^{1,\infty}(\Omega)}
  +\|u(\cdot,t)\|_{L^\infty(\Omega)}
  \le C,
  \quad\text{for all } t>0.
 \end{equation}
\end{theorem}

\begin{remark}\label{remark:comparison}
 (i) Condition \eqref{signal-hyp} includes the power-type bounds $|S(x,\rho,s)|\le s_0(s_1+s)^{-\gamma}$ for all $s_0>0$, $\gamma>0$ and $s_1\ge0$, so that Theorem~\ref{theorem:extension} removes the restrictions $\gamma>\frac12$ and $s_1>0$ imposed in the fluid-coupled case in \cite{AhnHwang}.
 Beyond that, \eqref{signal-hyp} admits arbitrarily slow decay such as $\chi'(s)=C(\ln(e+s))^{-\beta}$ with arbitrary $C>0$ and $\beta>0$.
 On choosing $u_0\equiv0$ and $\Phi\equiv\mathrm{const}$, Theorem~\ref{theorem:extension} moreover applies to fluid-free systems with tensor-valued sensitivities, and thus complements the result on scalar sensitivities with $\chi'>0$ from \cite{FujieSenba}.

 (ii) The decay requirement in \eqref{signal-hyp} cannot be dropped in general: for $S\equiv I$, the fluid-free version of \eqref{system} reduces to the classical parabolic--elliptic Keller--Segel system, for which some solutions emanating from initial data with large mass blow up in finite time~\cite{Nagai2001,SenbaSuzuki2001}; see also \cite{Winkler2020Acta} for corresponding blow-up results in the presence of prescribed fluid fields.

 (iii) The conditions from \cite{Le2026,LiXiangZhou} on density-dependent saturation do not cover \eqref{signal-hyp}, as the elliptic signal equation provides no pointwise bound of the form $c\ge Cn$.
 Table~\ref{table:literature} summarizes the results on boundedness in two-dimensional systems with elliptic signal equations.
\end{remark}

\begin{table}[ht]
\centering\small
\setlength{\tabcolsep}{4pt}
\renewcommand{\arraystretch}{1.2}
\caption{Boundedness results for 2D chemotaxis(-fluid) systems with elliptic signal equations.}
\label{table:literature}
\begin{tabular}{@{}p{0.23\textwidth}p{0.31\textwidth}p{0.40\textwidth}@{}}
\toprule
Reference & Model & Sensitivity condition\\
\midrule
Fujie--Senba \cite{FujieSenba}
 & No fluid; elliptic signal; scalar
 & $S=\chi'(c)I$, $\chi'(c)>0$, $\chi'(c)\to0$\\
\addlinespace
Ahn--Hwang \cite{AhnHwang}
 & Full Navier--Stokes; advected elliptic signal; tensor
 & $|S|\le s_0(s_1+c)^{-\gamma}$, $\gamma>\frac12$, $s_1>0$\\
\addlinespace
Le \cite{Le2026}
 & Full Navier--Stokes; advected elliptic signal; scalar
 & $S=S(n)$, $S(n)\to0$ as $n\to\infty$; density decay\\
\addlinespace
Theorem~\ref{theorem:extension}
 & Full Navier--Stokes; advected elliptic signal; tensor
 & $|S|\le\chi'(c)\to0$ as $c\to\infty$, uniformly in $x$ and $n$; no density decay\\
\bottomrule
\end{tabular}
\end{table}

\medskip
{\bf Main ideas.}
The proof of Theorem~\ref{theorem:extension} follows the general strategy of \cite{AhnHwang}, which combines space-time bounds for $n\ln(1+n)$ with a sequence of spatially localized entropy estimates, but it requires new ingredients precisely at those points where the restrictions $\gamma>\frac12$ and $s_1>0$ entered the analysis there: the former was needed to control $\int_\Omega(s_1+c)^{-2\gamma}|\nabla c|^2dx$, and thereby the entropy production and the fluid energy, whereas the latter compensated for the lack of a positive lower bound for $c$ in the presence of fluid transport.

Since $S$ may be singular at $c=0$, local solutions are constructed after cutting off $S$ at small signal levels (Lemma~\ref{lemma:local} and \eqref{signal-cutoffs}). This cut-off is inactive, as the $c$-equation enforces a uniform-in-time positive lower bound for $c$ also in the fluid-coupled case, which we derive from a representation of $c$ through the semigroup associated with a frozen drift-diffusion operator (Lemma~\ref{lemma:frozen-signal}).
The core step, in Section~\ref{section:entropy-u}, tests the $c$-equation against $\Psi(c)$ with the sublinear function $\Psi(s)=\int_{c_*}^s\chi'(r)^2dr$. By a Trudinger--Moser type inequality from \cite{Winkler2020}, $\int_\Omega\chi'(c)^2|\nabla c|^2dx$ is bounded by an arbitrarily small multiple of $\int_\Omega n\ln(1+n)dx$ plus a constant depending on that multiple, which yields space-time bounds for $n\ln(1+n)$ (Lemma~\ref{lemma:signal-entropy}) and hence, as in \cite{AhnHwang,FuestWinkler2024}, energy and $L^8$ bounds for $u$ (Lemma~\ref{lemma:fluid}).
In Section~\ref{section:boundedness}, a cut-off function with small Dirichlet integral gives smallness of $\int c^{-3}|\nabla c|^2dx$ on small balls. Combined with the splitting $\chi'(s)\le\varepsilon+\Lambda(\varepsilon)s^{-3/2}$ (Lemma~\ref{lemma:signal-replacements}), this controls the taxis terms in localized entropy estimates (Lemmas~\ref{sa-local-quartic} and \ref{sa-local-entropy}). By a covering argument, the resulting local bounds provide global-in-space estimates for $n$, which improve the regularity of $c$ and $u$ and finally lead to a Moser-type iteration (Lemma~\ref{lemma:closing}).

\medskip
Our paper is organized as follows. Section~\ref{section:preliminaries} is devoted to preliminaries, including the local existence of solutions, a uniform positive lower bound and an $L^8$ bound for the signal, and two auxiliary inequalities. In Section~\ref{section:entropy-u}, we exploit the decay of $\chi'$ to derive space-time bounds for $n\ln(1+n)$ as well as energy and $L^8$ bounds for the fluid velocity. Finally, in Section~\ref{section:boundedness}, we establish localized entropy estimates and $L^\infty$ bounds, and provide the proof of Theorem~\ref{theorem:extension}.

\section{Preliminaries}\label{section:preliminaries}

\subsection{Notation and local existence}

Throughout the sequel, we denote the norm in $L^p(\Omega)$, $p\in[1,\infty]$, by $\|\cdot\|_{L^p(\Omega)}$, regardless of whether scalar or vector-valued functions are concerned, and for $E\subset\mathbb R^2$ we abbreviate $\fint_E:=\frac1{|E|}\int_E$. We moreover write $[\cdot]_+:=\max\{\cdot,0\}$, and let $\mathcal P$ denote the Helmholtz projection in $L^2(\Omega;\mathbb R^2)$.
In the statements of our lemmas, the letter $C$ denotes a positive constant which may vary from statement to statement, and we write $C(\delta)$ whenever a dependence on the radius $\delta$ introduced in Section~\ref{section:boundedness} is to be emphasized. Within proofs we shall use numbered constants $C_1,C_2,\dots$, the values of which are fixed only within the respective proof.

As the sensitivities admitted in \eqref{S-reg} and \eqref{signal-hyp} may be singular at $s=0$, we shall first concentrate on tensors which are regular up to $s=0$. Precisely, we let $\mathcal S$ denote
\begin{equation}\label{S-class}
 \mathcal S:=\{\,S=(S_{ij})_{i,j\in\{1,2\}}\,|\, \eqref{signal-hyp} \text{ holds and } S_{ij}\in C^2\left(\overline\Omega\times[0,\infty)^2\right)
  \text{ for all } i,j\in\{1,2\}\}.
\end{equation}
In the proof of Theorem~\ref{theorem:extension}, the general case will be reduced to this situation by cutting off $S$ at small values of $c$. We fix the same upper bound $\chi'$ in \eqref{signal-hyp} for all $S\in\mathcal S$. With this choice the constants in our a priori estimates are uniform over $\mathcal S$.

As $S$ need not vanish on $\partial\Omega$, the boundary condition for $n$ in \eqref{system} is of nonlinear conormal type. Local classical solutions which enjoy a handy extensibility criterion can nevertheless be constructed by a Schauder fixed point argument: given $\tilde n$, one first determines $u$ and $c$ from the third and second equations in \eqref{system} with $n$ replaced by $\tilde n$, and then solves the linear problem
\[
 n_t+u\cdot\nabla n=\nabla\cdot(\nabla n-nb),
 \quad\text{in } \Omega,
 \quad
 (\nabla n-nb)\cdot\nu=0,
 \quad\text{on } \partial\Omega,
\]
with $b:=S(x,\tilde n,c)\nabla c$, for which H\"older and Schauder estimates up to $\partial\Omega$ are available.
This yields the following (cf.~also \cite[Lemma 2.1]{AhnHwang}).
\begin{lemma}\label{lemma:local}
 Let $S\in\mathcal S$. Then there exist $T_{\max}\in(0,\infty]$ and uniquely determined functions
 \[
  \left\{ \begin{array}{l}
  n\in C^0\left([0,T_{\max});C^0(\overline\Omega)\right)\cap C^{2,1}\left(\overline\Omega\times(0,T_{\max})\right),\\[1mm]
  c\in C^{2,0}\left(\overline\Omega\times(0,T_{\max})\right),\\[1mm]
  u\in C^0\left([0,T_{\max});D(A^\alpha)\right)\cap C^{2,1}\left(\overline\Omega\times(0,T_{\max});\mathbb R^2\right),
  \quad\text{and}\\[1mm]
  P\in C^{1,0}\left(\overline\Omega\times(0,T_{\max})\right)
  \end{array} \right.
 \]
 such that $n>0$ and $c>0$ in $\overline\Omega\times(0,T_{\max})$, that $\int_\Omega P(x,t)\,dx=0$ for all $t\in(0,T_{\max})$, that $(n,c,u,P)$ solves \eqref{system} in the classical sense in $\Omega\times(0,T_{\max})$, and that
 \begin{equation}\label{sa-continuation}
  \text{if } T_{\max}<\infty,
  \quad\text{then}\quad
  \limsup_{t\nearrow T_{\max}}\|n(\cdot,t)\|_{L^\infty(\Omega)}=\infty.
 \end{equation}
 Moreover,
 \begin{equation}\label{mass}
  \int_\Omega n(x,t)\,dx=\int_\Omega c(x,t)\,dx=M,
  \quad\text{for all } t\in(0,T_{\max}).
 \end{equation}
\end{lemma}

\subsection{A lower bound and an \texorpdfstring{$L^8$}{L8} bound for the signal}

Let us show that the signal $c$ has a positive lower bound uniform in time, and belongs to $L^8(\Omega)$. Our argument relies on a representation of $c$ through the semigroup associated with a frozen drift-diffusion operator.

\begin{lemma}\label{lemma:frozen-signal}
 There exist $k>0$ and $C>0$, both depending on $\Omega$ only, such that if $T\in(0,\infty]$, $n\in C^0(\overline\Omega\times(0,T))$, $c\in C^{2,0}(\overline\Omega\times(0,T))$ and $u\in C^{1,0}(\overline\Omega\times(0,T);\mathbb R^2)$ are such that
 \[
 n\ge0 \text{ and }\int_\Omega n(x,t)\,dx=M, \quad\text{for all } t\in(0,T),
 \]
  that
  \[
  \nabla\cdot u=0, \quad\text{in } \Omega\times(0,T) \quad\text{and}\quad u=0, \quad\text{on } \partial\Omega\times(0,T),
  \]
   and that
 \[
  0=\Delta c-u\cdot\nabla c-c+n,
  \quad\text{in } \Omega\times(0,T)
  \quad\text{and}\quad
  \nabla c\cdot\nu=0,
  \quad\text{on } \partial\Omega\times(0,T),
 \]
 then
 \begin{equation}\label{sa-frozen-bounds}
  c\ge kM, \quad\text{in } \overline\Omega\times(0,T)
  \quad\text{and}\quad
  \|c(\cdot,t)\|_{L^8(\Omega)}\le CM,
  \quad\text{for all } t\in(0,T).
 \end{equation}
\end{lemma}
\begin{proof}
Fix $T$, $n$, $c$ and $u$ as in the lemma. Let $t\in(0,T)$ be arbitrary, and write
 \[
 w:=u(\cdot,t).
 \]
 For $\psi\in C^0(\overline\Omega)$, we let $v_\psi$ denote the solution of
 \begin{equation}\label{sa-frozen-auxiliary}
  \left\{ \begin{array}{ll}
  \partial_\sigma v_\psi=\Delta v_\psi-w\cdot\nabla v_\psi,
  \quad & x\in\Omega,\ \sigma>0,\\[1mm]
  \nabla v_\psi\cdot\nu=0,
  \quad & x\in\partial\Omega,\ \sigma>0,\\[1mm]
  v_\psi(x,0)=\psi(x),
  \quad & x\in\Omega,
  \end{array} \right.
 \end{equation}
 where we note that as $w$ does not depend on $\sigma$, the auxiliary variable $\sigma$ may range over all of $(0,\infty)$. All subsequent calculations can first be performed for smooth $\psi$ and then be extended by approximation.
 Since $\nabla\cdot w=0$ in $\Omega$ and $w\cdot\nu=0$ on $\partial\Omega$, integrating \eqref{sa-frozen-auxiliary} shows that
 \[
 \int_\Omega v_\psi(x,\sigma)\,dx=\int_\Omega\psi\,dx, \quad\text{for all } \sigma>0,
 \]
  while the maximum principle, applied also to $v_{|\psi|}\pm v_\psi$, ensures that $v_\psi\ge0$ whenever $\psi\ge0$, and that
 \begin{equation}\label{sa-frozen-contractions}
  \|v_\psi(\cdot,\sigma)\|_{L^1(\Omega)}\le\|\psi\|_{L^1(\Omega)}
  \quad\text{and}\quad
  \|v_\psi(\cdot,\sigma)\|_{L^\infty(\Omega)}\le\|\psi\|_{L^\infty(\Omega)},
  \quad\text{for all } \sigma>0.
 \end{equation}
 Moreover, an integration by parts shows that
 \[
 \frac{d}{d\sigma}\int_\Omega v_\psi^2dx=-2\int_\Omega|\nabla v_\psi|^2dx, \quad\text{for all } \sigma>0.
 \]
 The Nash inequality gives a constant $C_1>0$, depending only on $\Omega$, such that
 \[
 \|q\|_{L^2(\Omega)}^4\le C_1\|q\|_{L^1(\Omega)}^2(\|\nabla q\|_{L^2(\Omega)}^2+\|q\|_{L^2(\Omega)}^2),\quad\text{for all } q\in W^{1,2}(\Omega).
 \]
Combining this inequality with \eqref{sa-frozen-contractions} gives, for $\psi\not\equiv0$,
 \[
  \frac{d}{d\sigma}\|v_\psi\|_{L^2(\Omega)}^2
  \le2\|v_\psi\|_{L^2(\Omega)}^2-\frac2{C_1\|\psi\|_{L^1(\Omega)}^2}\|v_\psi\|_{L^2(\Omega)}^4,
  \quad\text{for all } \sigma>0.
 \]
 Thus, an ODE comparison argument yields
 \[
  \|v_\psi(\cdot,\sigma)\|_{L^2(\Omega)}^2
  \le\frac{C_1\|\psi\|_{L^1(\Omega)}^2}{1-e^{-2\sigma}}
  \le C_1\left(1+\frac1{2\sigma}\right)\|\psi\|_{L^1(\Omega)}^2,
  \quad\text{for all } \sigma>0.
 \]
 With $C_2:=\sqrt{C_1}$, we then obtain that
 \begin{equation}\label{sa-frozen-one-two}
  \|v_\psi(\cdot,\sigma)\|_{L^2(\Omega)}\le C_2\left(1+\sigma^{-\frac12}\right)\|\psi\|_{L^1(\Omega)},
  \quad\text{for all } \sigma>0 \text{ and } \psi\in C^0(\overline\Omega),
 \end{equation}
 where the case $\psi\equiv0$ is trivial.

 In order to turn this into an estimate in $L^\infty(\Omega)$, for $\zeta\in C^0(\overline\Omega)$ we let $\tilde v_\zeta$ denote the solution of the problem obtained from \eqref{sa-frozen-auxiliary} upon replacing $w$ by $-w$ and $\psi$ by $\zeta$. Then, given $\sigma>0$, an integration by parts shows that
 \[
  \frac{d}{dr}\int_\Omega v_\psi(x,r)\tilde v_\zeta(x,\sigma-r)\,dx=0,
  \quad\text{for all } r\in(0,\sigma).
 \]
 The Neumann conditions cancel the diffusion boundary terms. The drift term vanishes because $\nabla\cdot w=0$ and $w\cdot\nu=0$ on $\partial\Omega$. Comparing the values at $r=0$ and $r=\sigma$, we obtain that
 \[
 \int_\Omega v_\psi(\cdot,\sigma)\zeta\,dx=\int_\Omega\psi\tilde v_\zeta(\cdot,\sigma)\,dx,
 \]
  and since \eqref{sa-frozen-one-two} remains valid for $\tilde v_\zeta$, this implies that
 \[
  \left|\int_\Omega v_\psi(\cdot,\sigma)\zeta\,dx\right|
  \le\|\psi\|_{L^2(\Omega)}\|\tilde v_\zeta(\cdot,\sigma)\|_{L^2(\Omega)}
  \le C_2\left(1+\sigma^{-\frac12}\right)\|\psi\|_{L^2(\Omega)}\|\zeta\|_{L^1(\Omega)}.
 \]
 Taking the supremum over all $\zeta\in C^0(\overline\Omega)$ with $\|\zeta\|_{L^1(\Omega)}\le1$, we infer that
 \[
 \|v_\psi(\cdot,\sigma)\|_{L^\infty(\Omega)}\le C_2(1+\sigma^{-1/2})\|\psi\|_{L^2(\Omega)}, \quad\text{for all } \sigma>0,
 \]
  and combining this with \eqref{sa-frozen-one-two} upon restarting \eqref{sa-frozen-auxiliary} at $\frac\sigma2$, we see that
 \begin{equation}\label{sa-frozen-smoothing}
  \|v_\psi(\cdot,\sigma)\|_{L^\infty(\Omega)}
  \le C_2^2\left(1+\left(\frac2\sigma\right)^{\frac12}\right)^2\|\psi\|_{L^1(\Omega)}
  \le C_3\left(1+\sigma^{-1}\right)\|\psi\|_{L^1(\Omega)},
  \quad\text{for all } \sigma>0
 \end{equation}
 with $C_3:=4C_2^2$.

Let $\mu_1>0$ denote the first nonzero Neumann eigenvalue of $-\Delta$ in $\Omega$. Since
\[
\int_\Omega v_\psi(x,\sigma)dx=\int_\Omega\psi\,dx,
\]
 the above energy identity together with the Poincar\'e inequality entails that
 \[
  \left\|v_\psi(\cdot,\sigma)-\fint_\Omega\psi\,dx\right\|_{L^2(\Omega)}
  \le e^{-\mu_1(\sigma-r)}\left\|v_\psi(\cdot,r)-\fint_\Omega\psi\,dx\right\|_{L^2(\Omega)},
  \quad\text{for all } \sigma>r>0.
 \]
 As constants solve \eqref{sa-frozen-auxiliary}, applying the above $L^2$--$L^\infty$ estimate on $(\sigma-1,\sigma)$ and \eqref{sa-frozen-one-two} on $(0,1)$, we find $C_4>0$ such that
 \[
  \left\|v_\psi(\cdot,\sigma)-\fint_\Omega\psi\,dx\right\|_{L^\infty(\Omega)}
  \le C_4e^{-\mu_1\sigma}\|\psi\|_{L^1(\Omega)},
  \quad\text{for all } \sigma\ge2 \text{ and } \psi\in C^0(\overline\Omega).
 \]
 Fixing $\Sigma\ge2$ such that $C_4e^{-\mu_1\Sigma}\le\frac1{2|\Omega|}$, we conclude that for any $0\le \psi\in C^0(\overline\Omega)$,
 \begin{equation}\label{sa-frozen-lower}
  v_\psi(\cdot,\sigma)\ge\frac1{2|\Omega|}\int_\Omega\psi\,dx,
  \quad\text{in } \Omega,
  \quad\text{for all } \sigma\ge\Sigma.
 \end{equation}
 The following computation is first carried out for initial data from $C_0^\infty(\Omega)$, for which $v_\psi$ is smooth up to $\sigma=0$, and then extended to $\psi=n(\cdot,t)$ by approximation in $L^2(\Omega)$, using \eqref{sa-frozen-contractions} and the unique solvability of the Neumann problem below in $W^{1,2}(\Omega)$.
 Now the function
 \[
 z:=\int_0^\infty e^{-\sigma}v_{n(\cdot,t)}(\cdot,\sigma)\,d\sigma
 \]
  is well-defined due to \eqref{sa-frozen-contractions}, and an integration by parts with respect to $\sigma$ shows that
 \[
  z-\Delta z+w\cdot\nabla z
  =\int_0^\infty e^{-\sigma}\left(v_{n(\cdot,t)}-\partial_\sigma v_{n(\cdot,t)}\right)\,d\sigma
  =-\left[e^{-\sigma}v_{n(\cdot,t)}\right]_{\sigma=0}^{\sigma=\infty}
  =n(\cdot,t),
  \quad\text{in } \Omega,
 \]
 and that $\nabla z\cdot\nu=0$ on $\partial\Omega$. By the uniqueness of the solution to this Neumann problem,
 \[
  c(\cdot,t)=\int_0^\infty e^{-\sigma}v_{n(\cdot,t)}(\cdot,\sigma)\,d\sigma.
 \]
 Due to $v_{n(\cdot,t)}\ge0$, \eqref{sa-frozen-lower} and $\int_\Omega n(x,t)dx=M$, this entails that
 \[
  c(\cdot,t)\ge\int_\Sigma^\infty e^{-\sigma}\cdot\frac M{2|\Omega|}\,d\sigma
  =\frac{e^{-\Sigma}}{2|\Omega|}\cdot M,
  \quad\text{in } \Omega,
 \]
 so that the first claim in \eqref{sa-frozen-bounds} holds with $k:=\frac{e^{-\Sigma}}{2|\Omega|}$.
 Finally, \eqref{sa-frozen-contractions} and \eqref{sa-frozen-smoothing} show that
 \[
  \|v_{n(\cdot,t)}(\cdot,\sigma)\|_{L^8(\Omega)}
  \le\|v_{n(\cdot,t)}(\cdot,\sigma)\|_{L^\infty(\Omega)}^{\frac78}\|v_{n(\cdot,t)}(\cdot,\sigma)\|_{L^1(\Omega)}^{\frac18}
  \le C_3^{\frac78}\left(1+\sigma^{-1}\right)^{\frac78}M,
  \quad\text{for all } \sigma>0,
 \]
 so that by Minkowski's inequality,
 \[
  \|c(\cdot,t)\|_{L^8(\Omega)}
  \le C_3^{\frac78}M\int_0^\infty e^{-\sigma}\left(1+\sigma^{-1}\right)^{\frac78}d\sigma,
 \]
 where the integral on the right is finite. As $C_3$ and $\Sigma$, and hence also $k$, depend on $\Omega$ only, this completes the proof.
\end{proof}

From now on, $(n,c,u,P)$ and $T_{\max}$ denote the corresponding solution of \eqref{system} and its maximal existence time from Lemma~\ref{lemma:local}, and we let
\begin{equation}\label{signal-inputs}
 c_*:=kM,
\end{equation}
with $k>0$ taken from Lemma~\ref{lemma:frozen-signal}, so that for $S\in\mathcal S$ we have $c\ge c_*>0$ in $\overline\Omega\times(0,T_{\max})$.

\subsection{A Trudinger--Moser type inequality and a comparison lemma}

We use the following consequence of a Trudinger--Moser type inequality from \cite[Lemma 2.2]{Winkler2020} (see also \cite[Lemma 2.3]{AhnHwang}).
\begin{lemma}\label{lemma:functional}
 There exists $C>0$ such that whenever $f\in C^0(\overline\Omega)$ is nonnegative with $\int_\Omega f\,dx=M$ and $g\in W^{1,2}(\Omega)$, for each $a>0$ we have
 \begin{equation}\label{TM}
  \int_\Omega f|g|\,dx
  \le\frac1a\int_\Omega f\ln\frac{|\Omega|f}M\,dx
  +CaM\int_\Omega|\nabla g|^2dx
  +CaM\left(\int_\Omega|g|\,dx\right)^2
  +\frac{CM}a.
 \end{equation}
\end{lemma}

We also recall the following comparison lemma from \cite[Lemma 3.4]{Winkler2019} (see also \cite[Lemma 2.5]{AhnHwang}).

\begin{lemma}\label{lemma:ode}
 Let $t_0\in\mathbb R$, $T\in(t_0,\infty]$, $\mu>0$ and $b>0$, and suppose that the nonnegative function $h\in L^1_{\rm loc}([t_0,T))$ is such that with some $\tau_0\in(0,T-t_0)$,
 \[
  \frac1{\tau_0}\int_t^{t+\tau_0}h(\sigma)\,d\sigma\le b,
  \quad\text{for all } t\in(t_0,T-\tau_0).
 \]
 If $y\in C^0([t_0,T))\cap C^1((t_0,T))$ is nonnegative and satisfies
 \[
  y'(t)+\mu y(t)\le h(t),
  \quad\text{for all } t\in(t_0,T),
 \]
 then
 \begin{equation*}
  y(t)\le y(t_0)+\frac{b\tau_0}{1-e^{-\mu\tau_0}},
  \quad\text{for all } t\in(t_0,T).
 \end{equation*}
\end{lemma}

\section{Space-time bounds for \texorpdfstring{$n\ln(1+n)$}{n ln(1+n)}. Estimates for \texorpdfstring{$u$}{u}}\label{section:entropy-u}

\subsection{Exploiting the decay of \texorpdfstring{$\chi'$}{chi'}}

Our analysis will employ the decay of $\chi'$ only through the following two elementary consequences thereof.

\begin{lemma}\label{lemma:signal-replacements}
 Let
 \[
  \Psi(s):=\int_{c_*}^s\chi'(r)^2\,dr,
  \quad s\ge c_*.
 \]
 Then for each $\xi>0$, the number
 \[
  J(\xi):=\int_{c_*}^\infty\left[\chi'(r)^2-\xi\right]_+\,dr
 \]
 is finite, and
 \begin{equation}\label{affine}
  \Psi(s)\le\xi(s-c_*)+J(\xi),
  \quad\text{for all } s\ge c_*,
 \end{equation}
 so that, in particular, $ \Psi(s)/s \to0$ as $s\to\infty$. Moreover, for each $\varepsilon>0$ the number
 \[
  \Lambda(\varepsilon):=\sup_{r\ge c_*}r^{\frac32}\left[\chi'(r)-\varepsilon\right]_+
 \]
 is finite, and
 \begin{equation}\label{split}
  \chi'(s)\le\varepsilon+\Lambda(\varepsilon)s^{-\frac32},
  \quad\text{for all } s\ge c_*.
 \end{equation}
\end{lemma}
\begin{proof}
 Given $\xi>0$, we can find $s_\xi>c_*$ such that $\chi'(r)^2\le\xi$ for all $r\ge s_\xi$, whence $J(\xi)$ is finite due to the continuity of $\chi'$ on $[c_*,s_\xi]$. Since
 \[
 \chi'(r)^2\le\xi+[\chi'(r)^2-\xi]_+, \quad\text{for all } r\ge c_*,
 \]
  \eqref{affine} results upon integration, and as $\xi>0$ was arbitrary, \eqref{affine} entails that
  \[
  \limsup_{s\to\infty}\frac{\Psi(s)}s\le\xi
  \]
   for any such $\xi$. Similarly, for $\varepsilon>0$ we can pick $s_\varepsilon>c_*$ such that $\chi'(r)\le\varepsilon$ for all $r\ge s_\varepsilon$, so that the supremum defining $\Lambda(\varepsilon)$ actually extends over the interval $[c_*,s_\varepsilon]$ only, and \eqref{split} holds.
\end{proof}

The following lemma provides an estimate for the space-time integral of $n\ln(1+n)$.
\begin{lemma}\label{lemma:signal-entropy}
 There exists $C>0$ such that for each $S\in\mathcal S$,
 \begin{equation}\label{entropy-integral}
  \int_t^{t+\tau}\int_\Omega n\ln(1+n)\,dx\,d\sigma\le C,
  \quad\text{for all } t\in(0,T_{\max}-\tau),
 \end{equation}
 where $\tau=\min\{1,\frac12T_{\max}\}$.
\end{lemma}
\begin{proof}
 Let $S\in\mathcal S$. We take $C_1=C>0$ from Lemma~\ref{lemma:functional}, and apply \eqref{TM} with $f$, $g$ and $a$ replaced by $n(\cdot,t)$, $\ln(1+n(\cdot,t))$ and $2$, respectively. Since $n\ln n\le n\ln(1+n)$ and $\ln(1+n)\le n$, by \eqref{mass} this shows that
 \[
  \int_\Omega n\ln(1+n)\,dx
  \le\frac12\int_\Omega n\ln(1+n)\,dx
  +\frac M2\left|\ln\frac{|\Omega|}M\right|
  +2C_1M\int_\Omega|\nabla\ln(1+n)|^2dx
  +2C_1M^3+\frac{C_1M}2,
 \]
so that with $C_2:=4C_1M+M|\ln\frac{|\Omega|}M|+4C_1M^3+C_1M$ we have
 \begin{equation}\label{entropy-functional}
  \int_\Omega n\ln(1+n)\,dx\le C_2\int_\Omega|\nabla\ln(1+n)|^2dx+C_2,
  \quad\text{for all } t\in(0,T_{\max}).
 \end{equation}
 We now fix
 \[
  \xi:=\frac1{8C_1C_2M}>0
 \]
 and let
 \[
  \Psi_\xi(s):=\int_{c_*}^s\min\left\{\chi'(r)^2,\xi\right\}\,dr,
  \quad s\ge c_*,
 \]
 noting that $\Psi_\xi\in C^1([c_*,\infty))$ satisfies
 \[
 0\le\Psi_\xi(s)\le\xi(s-c_*)
 \quad\text{and}\quad \Psi(s)\le\Psi_\xi(s)+J(\xi), \quad\text{for all } s\ge c_*,
 \]
  the latter because $\chi'(r)^2\le\min\{\chi'(r)^2,\xi\}+[\chi'(r)^2-\xi]_+$ for all $r\ge c_*$.
 Since $c\ge c_*$ by \eqref{signal-inputs}, the function $\Psi(c)$ is well-defined, and testing the second equation in \eqref{system} against $\Psi(c)$ yields that
 \[
  \int_\Omega\chi'(c)^2|\nabla c|^2dx+\int_\Omega c\Psi(c)\,dx
  =\int_\Omega n\Psi(c)\,dx,
  \quad\text{for all } t\in(0,T_{\max}),
 \]
 because, with $\Theta(s):=\int_{c_*}^s\Psi(r)\,dr$ for $s\ge c_*$, we have
 \[
 \int_\Omega u\cdot\nabla c\,\Psi(c)\,dx=\int_\Omega u\cdot\nabla\Theta(c)\,dx=0.
 \]
 As $c\Psi(c)\ge0$, this entails that
 \begin{equation}\label{signal-truncation}
  \int_\Omega\chi'(c)^2|\nabla c|^2dx
  \le\int_\Omega n\Psi_\xi(c)\,dx+MJ(\xi),
  \quad\text{for all } t\in(0,T_{\max}).
 \end{equation}
 Here we apply Lemma~\ref{lemma:functional} with $f$, $g$ and $a$ replaced by $n(\cdot,t)$, $\Psi_\xi(c(\cdot,t))$ and $4C_2$, respectively, noting that $\Psi_\xi(c(\cdot,t))\in C^1(\overline\Omega)$ satisfies
 \[
  |\nabla\Psi_\xi(c)|^2=\min\left\{\chi'(c)^2,\xi\right\}^2|\nabla c|^2\le\xi\chi'(c)^2|\nabla c|^2,
\quad
  \int_\Omega|\Psi_\xi(c)|\,dx\le\xi\int_\Omega c\,dx=\xi M.
 \]
Since $4C_1C_2M\xi=\frac12$, this shows that
 \[
  \int_\Omega n\Psi_\xi(c)\,dx
  \le\frac1{4C_2}\int_\Omega n\ln(1+n)\,dx
  +\frac12\int_\Omega\chi'(c)^2|\nabla c|^2dx
  +C_3,
  \quad\text{for all } t\in(0,T_{\max})
 \]
 with $C_3:=\frac M{4C_2}|\ln\frac{|\Omega|}M|+4C_1C_2M^3\xi^2+\frac{C_1M}{4C_2}$, and thus, by \eqref{signal-truncation},
 \begin{equation}\label{signal-small}
  \int_\Omega\chi'(c)^2|\nabla c|^2dx
  \le\frac1{2C_2}\int_\Omega n\ln(1+n)\,dx+C_4,
  \quad\text{for all } t\in(0,T_{\max}),
 \end{equation}
 where $C_4:=2C_3+2MJ(\xi)$ is finite by Lemma~\ref{lemma:signal-replacements}.

 On the other hand, testing the first equation in \eqref{system} against $\frac1{1+n}$, by \eqref{signal-hyp} and Young's inequality we obtain for $t<T_{\max}$
 \begin{align*}
  -\frac{d}{dt}\int_\Omega\ln(1+n)\,dx+\int_\Omega|\nabla\ln(1+n)|^2dx
  &=\int_\Omega\frac n{1+n}(S\nabla c)\cdot\nabla\ln(1+n)\,dx\\
  &\le\frac12\int_\Omega|\nabla\ln(1+n)|^2dx+\frac12\int_\Omega\chi'(c)^2|\nabla c|^2dx.
 \end{align*}
Integrating over $(t,t+\tau)$ shows that due to \eqref{signal-small} and the fact that $\tau\le1$,
 \[
  \int_t^{t+\tau}\int_\Omega|\nabla\ln(1+n)|^2dx\,d\sigma
  \le2M+\frac1{2C_2}\int_t^{t+\tau}\int_\Omega n\ln(1+n)\,dx\,d\sigma+C_4,
 \]
for all $t\in(0,T_{\max}-\tau)$, and combining this with \eqref{entropy-functional}, we infer that
 \[
  \int_t^{t+\tau}\int_\Omega n\ln(1+n)\,dx\,d\sigma
  \le2C_2M+\frac12\int_t^{t+\tau}\int_\Omega n\ln(1+n)\,dx\,d\sigma+C_2C_4+C_2,
 \]
for all $t\in(0,T_{\max}-\tau)$.
 This yields \eqref{entropy-integral} with $C:=4C_2M+2C_2C_4+2C_2$, which, just like $C_1$, $C_2$ and $C_4$, depends on $\Omega$, $M$ and $\chi'$ only, and hence is independent of $S\in\mathcal S$.
\end{proof}

\subsection{Energy and \texorpdfstring{$L^8$}{L8} bounds for \texorpdfstring{$u$}{u}}

Using Lemma~\ref{lemma:signal-entropy} as in \cite[Lemma 3.3]{AhnHwang}, we bound $\|u(\cdot,t)\|_{L^2(\Omega)}$ uniformly in time. We also bound the integral of $\|\nabla u\|_{L^2(\Omega)}^2$ over every time interval of length at most one. These two estimates give a uniform $L^8(\Omega)$ bound for $u$ by an argument adapted from \cite[Lemma 2.4]{FuestWinkler2024}.

\begin{lemma}\label{lemma:fluid}
 There exists $C>0$ such that for each $S\in\mathcal S$,
 \begin{equation}\label{fluid-energy}
  \int_\Omega|u(x,t)|^2dx\le C,
  \quad\text{for all } t\in(0,T_{\max}),
 \end{equation}
 \begin{equation}\label{fluid-dissipation}
  \int_t^{t+\tau}\int_\Omega|\nabla u|^2dx\,d\sigma\le C,
  \quad\text{for all } t\in(0,T_{\max}-\tau)
 \end{equation}
 and
 \begin{equation}\label{fluid-L8}
  \|u(\cdot,t)\|_{L^8(\Omega)}\le C,
  \quad\text{for all } t\in(0,T_{\max}),
 \end{equation}
 where $\tau=\min\{1,\frac12T_{\max}\}$.
\end{lemma}
\begin{proof}
 Let $S\in\mathcal S$. The estimates \eqref{fluid-energy} and \eqref{fluid-dissipation} can be derived as in the proof of \cite[Lemma 3.3]{AhnHwang}. For the sake of completeness, we briefly recall the main steps.
 We let $\lambda_1>0$ denote the smallest eigenvalue of $A$, so that
 \begin{equation}\label{sa-fluid-poincare}
  \int_\Omega|w|^2dx\le\frac1{\lambda_1}\int_\Omega|\nabla w|^2dx,
  \quad\text{for all } w\in D(A^{\frac12}),
 \end{equation}
 and take $C_1>0$ and $C_2>0$ from Lemma~\ref{lemma:functional} and Lemma~\ref{lemma:signal-entropy}, respectively.
 Testing the third equation in \eqref{system} against $u$, we see that
 \[
  \frac12\frac{d}{dt}\int_\Omega|u|^2dx+\int_\Omega|\nabla u|^2dx
  =\int_\Omega n\nabla\Phi\cdot u\,dx
  \le\|\nabla\Phi\|_{L^\infty(\Omega)}\int_\Omega n|u|\,dx,
  \quad\text{for all } t\in(0,T_{\max}).
 \]
We apply Lemma~\ref{lemma:functional} with $f$ and $g$ replaced by $n(\cdot,t)$ and $|u(\cdot,t)|$, respectively, and with
 \[
  a:=\frac1{2C_1M\left(1+\frac{|\Omega|}{\lambda_1}\right)\left(1+\|\nabla\Phi\|_{L^\infty(\Omega)}\right)},
 \]
 and use that $|\nabla|u||\le|\nabla u|$ a.e., that $(\int_\Omega|u|dx)^2\le\frac{|\Omega|}{\lambda_1}\int_\Omega|\nabla u|^2dx$ by \eqref{sa-fluid-poincare}, and that
 \[
 \int_\Omega n\ln\frac{|\Omega|n}M\,dx\le\int_\Omega n\ln(1+n)\,dx+M\left|\ln\frac{|\Omega|}M\right|,
 \]
  to infer that
 \[
  \|\nabla\Phi\|_{L^\infty(\Omega)}\int_\Omega n|u|\,dx
  \le\frac12\int_\Omega|\nabla u|^2dx
  +\frac{\|\nabla\Phi\|_{L^\infty(\Omega)}}a\left\{\int_\Omega n\ln(1+n)\,dx+M\left|\ln\frac{|\Omega|}M\right|+C_1M\right\},
 \]
 for all $t\in(0,T_{\max})$. Consequently,
 \begin{equation}\label{sa-fluid-energy}
  \frac{d}{dt}\int_\Omega|u|^2dx+\int_\Omega|\nabla u|^2dx
  \le C_3\left\{1+\int_\Omega n\ln(1+n)\,dx\right\},
  \quad\text{for all } t\in(0,T_{\max})
 \end{equation}
 with $C_3:=1+\frac2a\|\nabla\Phi\|_{L^\infty(\Omega)}(1+M|\ln\frac{|\Omega|}M|+C_1M)$.

 By \eqref{sa-fluid-poincare}, the function $y(t):=\int_\Omega|u(x,t)|^2dx$, $t\in[0,T_{\max})$, thus satisfies
 \[
 y'+\lambda_1y\le h, \quad\text{in } (0,T_{\max})
 \]
  with
 \[
 h(t):=C_3\left\{1+\int_\Omega n(x,t)\ln(1+n(x,t))dx\right\},
 \]
  where $\int_t^{t+\tau}h(\sigma)d\sigma\le C_3(1+C_2)$ for all $t\in(0,T_{\max}-\tau)$ by Lemma~\ref{lemma:signal-entropy}. If $T_{\max}\ge2$, then $\tau=1$, and Lemma~\ref{lemma:ode} applies with $t_0:=0$, $\tau_0:=1$, $\mu:=\lambda_1$ and $b:=C_3(1+C_2)$. Otherwise, if $T_{\max}<2$, then $T_{\max}=2\tau$, so that $\int_0^th(\sigma)d\sigma\le2C_3(1+C_2)$ and hence, as $y'\le h$, also $y(t)\le y(0)+2C_3(1+C_2)$ for all $t\in(0,T_{\max})$. In both cases,
 \[
  \int_\Omega|u|^2dx\le C_4:=\int_\Omega|u_0|^2dx+\frac{2C_3(1+C_2)}{1-e^{-\lambda_1}},
  \quad\text{for all } t\in(0,T_{\max}),
 \]
 which proves \eqref{fluid-energy}, whereupon an integration of \eqref{sa-fluid-energy} over $(t,t+\tau)$ yields
 \[
  \int_t^{t+\tau}\int_\Omega|\nabla u|^2dx\,d\sigma\le C_5:=C_4+C_3(1+C_2),
  \quad\text{for all } t\in(0,T_{\max}-\tau)
 \]
 and hence \eqref{fluid-dissipation}.

 To prove \eqref{fluid-L8}, we adapt the argument of \cite[Lemma 2.4]{FuestWinkler2024}. The two-dimensional fractional-domain embeddings, spectral interpolation and Stokes semigroup estimates give $C_6>0$ such that
 \begin{equation}\label{sa-fluid-stokes-embeddings}
  \left\{ \begin{array}{ll}
  \|w\|_{L^\infty(\Omega)}\le C_6\|A^{\frac9{16}}w\|_{L^2(\Omega)},
  \quad & \text{for all } w\in D(A^{\frac9{16}}),\\[1mm]
  \|w\|_{L^8(\Omega)}\le C_6\|A^{\frac38}w\|_{L^2(\Omega)},
  \quad & \text{for all } w\in D(A^{\frac38}),\\[1mm]
  \|A^{\frac34}w\|_{L^{\frac83}(\Omega)}\le C_6\|A^{\frac78}w\|_{L^2(\Omega)},
  \quad & \text{for all } w\in D(A^{\frac78}),\\[1mm]
  \|A^{\frac38}w\|_{L^2(\Omega)}^2\le\|w\|_{L^2(\Omega)}^{\frac12}\|\nabla w\|_{L^2(\Omega)}^{\frac32},
  \quad & \text{for all } w\in D(A^{\frac12}),
  \end{array} \right.
 \end{equation}
 and that
 \[
  \|A^{\frac{15}{16}}e^{-\sigma A}w\|_{L^2(\Omega)}\le C_6\sigma^{-\frac{15}{16}}e^{-\frac{\lambda_1}2\sigma}\|w\|_{L^2(\Omega)},
  \quad\text{for all } \sigma>0 \text{ and } w\in L^2_\sigma(\Omega).
 \]
 We split $u=z+v$, where
 \[
  z(\cdot,t):=e^{-tA}u_0+\int_0^te^{-(t-\sigma)A}\mathcal P\left(n(\cdot,\sigma)\nabla\Phi\right)\,d\sigma
  \quad\text{and}\quad
  v(\cdot,t):=u(\cdot,t)-z(\cdot,t).
 \]
 Given $\sigma>0$ and $\psi\in C^0(\overline\Omega;\mathbb R^2)$, for each smooth compactly supported divergence-free test field $w$,
 we can use the self-adjointness of $A^{\frac38}e^{-\sigma A}$ and of $\mathcal P$, the first inequality in \eqref{sa-fluid-stokes-embeddings} and the above smoothing estimate to see that
 \begin{align*}
  \left|\int_\Omega A^{\frac38}e^{-\sigma A}\mathcal P\psi\cdot w\,dx\right|
  &=\left|\int_\Omega\psi\cdot A^{\frac38}e^{-\sigma A}w\,dx\right|\\
  &\le C_6\|\psi\|_{L^1(\Omega)}\|A^{\frac{15}{16}}e^{-\sigma A}w\|_{L^2(\Omega)}
  \le C_6^2\sigma^{-\frac{15}{16}}e^{-\frac{\lambda_1}2\sigma}\|\psi\|_{L^1(\Omega)}\|w\|_{L^2(\Omega)},
 \end{align*}
 so that
 \[
 \|A^{\frac38}e^{-\sigma A}\mathcal P\psi\|_{L^2(\Omega)}\le C_6^2\sigma^{-\frac{15}{16}}e^{-\frac{\lambda_1}2\sigma}\|\psi\|_{L^1(\Omega)}.
 \]
Here we used the density of these test fields in $L^2_\sigma(\Omega)$. Since $9/16+3/8=15/16<1$, the time kernel is integrable at zero. As $\|n(\cdot,\sigma)\nabla\Phi\|_{L^1(\Omega)}\le M\|\nabla\Phi\|_{L^\infty(\Omega)}$ by \eqref{mass}, we thus obtain that
 \begin{equation}\label{sa-fluid-force}
  \|A^{\frac38}z(\cdot,t)\|_{L^2(\Omega)}
  \le\|A^{\frac38}u_0\|_{L^2(\Omega)}+C_6^2M\|\nabla\Phi\|_{L^\infty(\Omega)}\int_0^\infty\sigma^{-\frac{15}{16}}e^{-\frac{\lambda_1}2\sigma}d\sigma =: C_7,
  \quad\text{for all } t\in(0,T_{\max}).
 \end{equation}
 The remainder $v$ satisfies
 \[
 v_t+Av=-\mathcal P[(u\cdot\nabla)u],\quad\text{in } \Omega\times(0,T_{\max})\quad\text{and}\quad v(\cdot,0)=0,
 \]
  and since $u_0\in D(A^\alpha)$ with $\alpha>\frac12$, both $u$ and $z$ are continuous at $t=0$ as functions with values in $D(A^{\frac38})$. Testing the equation for $v$ against $A^{\frac34}v$, and using the H\"older inequality and the third inequality in \eqref{sa-fluid-stokes-embeddings}, we obtain that
 \begin{align*}
  \frac12\frac{d}{dt}\|A^{\frac38}v\|_{L^2(\Omega)}^2+\|A^{\frac78}v\|_{L^2(\Omega)}^2
  &\le\|u\|_{L^8(\Omega)}\|\nabla u\|_{L^2(\Omega)}\|A^{\frac34}v\|_{L^{\frac83}(\Omega)}
  \\&\le\|A^{\frac78}v\|_{L^2(\Omega)}^2+\frac{C_6^2}4\|u\|_{L^8(\Omega)}^2\|\nabla u\|_{L^2(\Omega)}^2, \quad\text{for all } t\in(0,T_{\max}).
 \end{align*}
 Since $\|u\|_{L^8(\Omega)}^2\le2C_6^2(C_7^2+\|A^{\frac38}v\|_{L^2(\Omega)}^2)$ by \eqref{sa-fluid-stokes-embeddings} and \eqref{sa-fluid-force}, we have
 \begin{equation}\label{sa-fluid-remainder}
  Y'(t)\le C_6^4\|\nabla u(\cdot,t)\|_{L^2(\Omega)}^2Y(t),
  \quad\text{for all } t\in(0,T_{\max}),
 \end{equation}
where
$
  Y(t):=1+C_7^2+\|A^{\frac38}v(\cdot,t)\|_{L^2(\Omega)}^2$.
 Now any interval $[t_1,t_2]\subset[0,T_{\max})$ with $t_2-t_1\le1$ is contained in the union of at most two intervals of the form $[t,t+\tau]$ with $t\in[0,T_{\max}-\tau)$, so that \eqref{fluid-dissipation}, which extends to $t=0$ by Fatou's lemma, implies that $\int_{t_1}^{t_2}\|\nabla u(\cdot,\sigma)\|_{L^2(\Omega)}^2d\sigma\le2C_5$ whenever $0\le t_1<t_2<T_{\max}$ and $t_2-t_1\le1$. If $t\in[1,T_{\max})$, then using that $v=u-z$, the last inequality in \eqref{sa-fluid-stokes-embeddings}, \eqref{fluid-energy}, \eqref{sa-fluid-force} and the H\"older inequality, we see that
 \[
  \int_{t-1}^tY(\sigma)\,d\sigma
  \le1+3C_7^2+2C_4^{\frac14}\left(\int_{t-1}^t\|\nabla u(\cdot,\sigma)\|_{L^2(\Omega)}^2d\sigma\right)^{\frac34}
  \le C_8:=1+3C_7^2+2C_4^{\frac14}(2C_5)^{\frac34},
 \]
 so that we can find $\hat t\in[t-1,t]$ such that $Y(\hat t)\le C_8$, whence an integration of \eqref{sa-fluid-remainder} over $(\hat t,t)$ yields $Y(t)\le C_8e^{2C_6^4C_5}$. If $t\in(0,\min\{1,T_{\max}\})$, then since $v(\cdot,0)=0$, an integration of \eqref{sa-fluid-remainder} over $(0,t)$ shows that $Y(t)\le(1+C_7^2)e^{2C_6^4C_5}\le C_8e^{2C_6^4C_5}$. Therefore,
 \[
  \|u(\cdot,t)\|_{L^8(\Omega)}^2\le2C_6^2Y(t)\le2C_6^2C_8e^{2C_6^4C_5},
  \quad\text{for all } t\in(0,T_{\max}),
 \]
 which establishes \eqref{fluid-L8}, because all constants in this proof are independent of $S\in\mathcal S$.
\end{proof}

\section{Localized entropy estimates. Proof of Theorem~\ref{theorem:extension}}\label{section:boundedness}

\subsection{A cut-off function with small Dirichlet integral}
All spatial localizations in this section will be performed by means of a single family of cut-off functions, which combines the properties of the two cut-off functions used in \cite[Lemmas 2.6 and 3.5]{AhnHwang}. Here and below, we denote
\[
B_\delta(x_0):=\{x\in\mathbb R^2\,|\,|x-x_0|<\delta\},\quad\text{for } x_0\in\mathbb R^2\text{ and }\delta>0.
\]

\begin{lemma}\label{lemma:cutoff}
 There exists $C>0$ such that for each $\delta\in(0,e^{-1})$ one can find a radially symmetric function $\varphi_\delta\in C_0^\infty(\mathbb R^2)$ which is nonincreasing with respect to $|x|$, which satisfies $0\le\varphi_\delta\le1$ as well as
 \[
  \varphi_\delta\equiv1, \quad\text{in } B_{\delta^2}(0)
  \quad\text{and}\quad
  \varphi_\delta\equiv0, \quad\text{in } \mathbb R^2\setminus B_\delta(0),
 \]
 and which has the properties that
 \begin{equation}\label{cutoff-energy}
  \int_{\mathbb R^2}\varphi_\delta^2dx\le C\delta^2,
  \quad
  \int_{\mathbb R^2}|\nabla\varphi_\delta|^2dx\le\frac C{|\ln\delta|},
  \quad\text{and}\quad
  \int_{\mathbb R^2}|\nabla\varphi_\delta^2|^2dx\le\frac C{|\ln\delta|},
 \end{equation}
 and that with some $C(\delta)>0$,
 \begin{equation}\label{cutoff-gradient}
  |\nabla\varphi_\delta|\le C(\delta)\varphi_\delta^{\frac12},
  \quad\text{in } \mathbb R^2
  \quad\text{and}\quad
  \|\varphi_\delta\|_{W^{2,\infty}(\mathbb R^2)}+\|\varphi_\delta^{\frac43}\|_{W^{2,\infty}(\mathbb R^2)}\le C(\delta).
 \end{equation}
\end{lemma}
\begin{proof}
Fix a nonincreasing $\zeta\in C^\infty(\mathbb R)$ such that $\zeta\equiv1$ in $(-\infty,0]$ and $\zeta\equiv0$ in $[1,\infty)$, and given $\delta\in(0,e^{-1})$ we let
 \[
  \varphi_\delta(x):=\zeta^2\left(\frac{\ln\frac{|x|}{\delta^2}}{|\ln\delta|}\right),
  \quad\text{for } x\in\mathbb R^2\setminus\{0\},
  \quad
  \varphi_\delta(0):=1.
 \]
 Since $\ln\frac{|x|}{\delta^2}\le0$ for $0<|x|\le\delta^2$ and $\ln\frac{|x|}{\delta^2}\ge|\ln\delta|$ for $|x|\ge\delta$, the function $\varphi_\delta$ is smooth, radially symmetric and nonincreasing with respect to $|x|$, and satisfies $\varphi_\delta\equiv1$ in $B_{\delta^2}(0)$ and $\varphi_\delta\equiv0$ in $\mathbb R^2\setminus B_\delta(0)$. Its gradient vanishes outside the annulus $\{\delta^2<|x|<\delta\}$, inside which, as $\zeta=\varphi_\delta^{1/2}$ along the respective arguments,
 \[
  |\nabla\varphi_\delta(x)|
  =\frac{2\zeta|\zeta'|}{|x|\cdot|\ln\delta|}
  \le\frac{2\|\zeta'\|_{L^\infty(\mathbb R)}}{|x|\cdot|\ln\delta|}\varphi_\delta^{\frac12}(x).
 \]
 Hence, the first inequality in \eqref{cutoff-gradient} holds with $C(\delta):=\frac{2\|\zeta'\|_{L^\infty(\mathbb R)}}{\delta^2|\ln\delta|}$, and in polar coordinates we obtain that
 \[
  \int_{\mathbb R^2}|\nabla\varphi_\delta|^2dx
  \le\frac{4\|\zeta'\|_{L^\infty(\mathbb R)}^2}{|\ln\delta|^2}\int_{\{\delta^2<|x|<\delta\}}\frac{dx}{|x|^2}
  =\frac{8\pi\|\zeta'\|_{L^\infty(\mathbb R)}^2}{|\ln\delta|}.
 \]
 Together with the inequalities $|\nabla\varphi_\delta^2|\le2|\nabla\varphi_\delta|$ and $\int_{\mathbb R^2}\varphi_\delta^2dx\le|B_\delta(0)|=\pi\delta^2$, this establishes \eqref{cutoff-energy}.
 Finally, $\varphi_\delta^{\frac43}$ belongs to $C^1(\mathbb R^2)$ with $\nabla\varphi_\delta^{\frac43}=\frac43\varphi_\delta^{\frac13}\nabla\varphi_\delta$, and within the set $\{\varphi_\delta>0\}$, which is an open ball centered at $0$ due to the radial monotonicity of $\varphi_\delta$, we have
 \[
  \nabla^2\varphi_\delta^{\frac43}
  =\frac49\varphi_\delta^{-\frac23}\nabla\varphi_\delta\otimes\nabla\varphi_\delta
  +\frac43\varphi_\delta^{\frac13}\nabla^2\varphi_\delta,
 \]
 so that the first inequality in \eqref{cutoff-gradient} and the inequality $\varphi_\delta\le1$ ensure that $|\nabla^2\varphi_\delta^{\frac43}|$ is bounded in $\{\varphi_\delta>0\}$ by a constant depending on $\delta$ only. As $\nabla\varphi_\delta^{\frac43}$ is continuous in $\mathbb R^2$ and vanishes outside this ball it is Lipschitz continuous in $\mathbb R^2$, and hence also the second inequality in \eqref{cutoff-gradient} holds upon enlarging $C(\delta)$ if necessary.
\end{proof}

Given $\delta\in(0,e^{-1})$ and $x_0\in\overline\Omega$, we shall abbreviate
\begin{equation}\label{sa-local-plateau}
 \varphi(x):=\varphi_\delta(x-x_0),
 \quad x\in\overline\Omega,
\end{equation}
with $\varphi_\delta$ taken from Lemma~\ref{lemma:cutoff}. Then $0\le\varphi\le1$, $\varphi\equiv1$ in $\Omega\cap B_{\delta^2}(x_0)$ and $\varphi\equiv0$ in $\Omega\setminus B_\delta(x_0)$, and \eqref{cutoff-gradient} entails that $|\nabla\varphi|\le C(\delta)\varphi^{\frac12}$ in $\Omega$ and $\|\varphi\|_{W^{2,\infty}(\Omega)}+\|\varphi^{\frac43}\|_{W^{2,\infty}(\Omega)}\le C(\delta)$, where $C(\delta)$ is as in Lemma~\ref{lemma:cutoff} and thus, in particular, independent of $x_0$.

\subsection{Local bounds for the signal gradient}

We next derive localized estimates for $\nabla c$. In particular, the second part of the following lemma reveals that thanks to the lower bound $c\ge c_*$, the weighted quantity $\int_\Omega c^{-6}|\nabla c|^4\varphi^4dx$ can be controlled by arbitrarily small multiples of $\int_\Omega\frac{|\nabla n|^2}n\varphi^4dx$, provided that the radius $\delta$ is suitably small.

\begin{lemma}\label{sa-local-quartic}
 (i) There exists $C>0$ with the property that for each $\delta\in(0,e^{-1})$ one can find $C(\delta)>0$ such that whenever $S\in\mathcal S$ and $x_0\in\overline\Omega$, the function $\varphi$ from \eqref{sa-local-plateau} satisfies
 \begin{equation}\label{local-density-square}
  \int_\Omega n^2\varphi^4dx\le C\int_\Omega\frac{|\nabla n|^2}n\varphi^4dx+C(\delta),
  \quad\text{for all } t\in(0,T_{\max})
 \end{equation}
 and
 \begin{equation}\label{local-unweighted}
  \int_\Omega|\nabla c|^4\varphi^4dx\le C\int_\Omega\frac{|\nabla n|^2}n\varphi^4dx+C(\delta),
  \quad\text{for all } t\in(0,T_{\max}).
 \end{equation}

 (ii) For each $\eta>0$ there exists $\delta_\eta\in(0,e^{-2})$ with the property that for each $\delta\in(0,\delta_\eta)$ one can find $C(\delta)>0$ such that whenever $S\in\mathcal S$ and $x_0\in\overline\Omega$, the function $\varphi$ from \eqref{sa-local-plateau} satisfies
 \begin{equation}\label{local-weighted}
  \int_\Omega\frac{|\nabla c|^4}{c^6}\varphi^4dx\le\eta\int_\Omega\frac{|\nabla n|^2}n\varphi^4dx+C(\delta),
  \quad\text{for all } t\in(0,T_{\max}).
 \end{equation}
\end{lemma}
\begin{proof}
 Let $S\in\mathcal S$ and $x_0\in\overline\Omega$ be arbitrary. For $\delta\in(0,e^{-1})$, we let $C_1(\delta)>0$ be as in Lemma~\ref{lemma:cutoff}, so that $|\nabla\varphi|\le C_1(\delta)\varphi^{\frac12}$ and $\|\varphi\|_{W^{2,\infty}(\Omega)}+\|\varphi^{\frac43}\|_{W^{2,\infty}(\Omega)}\le C_1(\delta)$. Moreover, we take $C_2>0$ from Lemma~\ref{lemma:frozen-signal} and $C_3>0$ from Lemma~\ref{lemma:fluid}, so that for $t<T_{\max}$
 \begin{equation}\label{sa-local-inputs}
  c\ge c_*,
  \quad
  \|c\|_{L^8(\Omega)}\le C_2M,
  \quad
  \int_\Omega|u|^2dx\le C_3,
  \quad\text{and}\quad
  \|u\|_{L^8(\Omega)}\le C_3.
 \end{equation}

 (i) To derive \eqref{local-density-square}, we use $W^{1,1}(\Omega)\hookrightarrow L^2(\Omega)$ to fix $C_4>0$ such that
 \[
 \|z\|_{L^2(\Omega)}^2\le C_4\|\nabla z\|_{L^1(\Omega)}^2+C_4\|z\|_{L^1(\Omega)}^2, \quad\text{for all } z\in W^{1,1}(\Omega),
 \]
  and apply this to $n\varphi^2$ in place of $z$. Since by the Cauchy--Schwarz inequality and \eqref{mass},
 \[
  \int_\Omega|\nabla n|\varphi^2dx\le M^{\frac12}\left(\int_\Omega\frac{|\nabla n|^2}n\varphi^4dx\right)^{\frac12},
  \quad
  2\int_\Omega n\varphi|\nabla\varphi|\,dx\le2C_1(\delta)M,
  \quad
  \int_\Omega n\varphi^2dx\le M,
 \]
 this shows that
 \begin{equation}\label{sa-local-density-square}
  \int_\Omega n^2\varphi^4dx\le2C_4M\int_\Omega\frac{|\nabla n|^2}n\varphi^4dx+8C_4C_1^2(\delta)M^2+C_4M^2,
  \quad\text{for all } t\in(0,T_{\max}),
 \end{equation}
 and thus implies \eqref{local-density-square}.

To verify \eqref{local-unweighted}, we denote by $(1-\Delta_N)^{-1}$ the inverse of $1-\Delta$ under homogeneous Neumann boundary conditions, and recall known regularity properties of the Neumann problem, the trace theorem, the embedding $W^{2,\frac43}(\Omega)\hookrightarrow W^{1,4}(\Omega)$ and pointwise estimates for the associated Green function to fix $C_5>0$ such that, firstly,
 \[
  \|z\|_{W^{1,4}(\Omega)}\le C_5\|(1-\Delta)z\|_{L^{\frac43}(\Omega)}+C_5\|F\|_{W^{1,\frac43}(\Omega)},
 \]
 for all $z\in W^{2,\frac43}(\Omega)$ and $F\in W^{1,\frac43}(\Omega;\mathbb R^2)$ such that $\nabla z\cdot\nu=F\cdot\nu$ on $\partial\Omega$, that, secondly,
 \[
  \|(1-\Delta_N)^{-1}\nabla\cdot F\|_{W^{1,4}(\Omega)}\le C_5\|F\|_{L^4(\Omega)},
 \]
 for all $F\in C^1(\overline\Omega;\mathbb R^2)$ such that $F\cdot\nu=0$ on $\partial\Omega$, and that, thirdly,
 \[
  \|(1-\Delta_N)^{-1}z\|_{L^4(\Omega)}+\|\nabla(1-\Delta_N)^{-1}z\|_{L^{\frac43}(\Omega)}\le C_5\|z\|_{L^1(\Omega)},
  \quad\text{for all } z\in C^0(\overline\Omega).
 \]
 We then let
 \[
 \hat c:=(1-\Delta_N)^{-1}n \quad\text{and}\quad \check c:=c-\hat c.
 \]
  Since $u\cdot\nabla c=\nabla\cdot(uc)$ and $uc\cdot\nu=0$ on $\partial\Omega$, the second equation in \eqref{system} shows that
\[
  \check c=-(1-\Delta_N)^{-1}\nabla\cdot(uc),
  \]
   so that by the H\"older inequality and \eqref{sa-local-inputs}, for $t<T_{\max}$
 \[
  \|\nabla\check c\|_{L^4(\Omega)}\le C_5\|uc\|_{L^4(\Omega)}\le C_5\|u\|_{L^8(\Omega)}\|c\|_{L^8(\Omega)}\le C_2C_3C_5M,
 \]
 whereas \eqref{mass} ensures that for $t<T_{\max}$
 \[
 \|\hat c\|_{L^4(\Omega)}+\|\nabla\hat c\|_{L^{\frac43}(\Omega)}\le C_5M.
 \]
  Now $\hat c\varphi$ satisfies
 \[
  (1-\Delta)(\hat c\varphi)=n\varphi-2\nabla\hat c\cdot\nabla\varphi-\hat c\Delta\varphi,
  \quad\text{in } \Omega
  \quad\text{and}\quad
  \nabla(\hat c\varphi)\cdot\nu=\hat c\nabla\varphi\cdot\nu,
  \quad\text{on } \partial\Omega,
 \]
 where by Lemma~\ref{lemma:cutoff} we can find $C_6(\delta)>0$ such that
 \[
  \|2\nabla\hat c\cdot\nabla\varphi+\hat c\Delta\varphi\|_{L^{\frac43}(\Omega)}
  +\|\hat c\nabla\varphi\|_{W^{1,\frac43}(\Omega)}
  +\|\hat c\nabla\varphi\|_{L^4(\Omega)}
  \le C_6(\delta),
  \quad\text{for all } t\in(0,T_{\max}).
 \]
 Since $\varphi\nabla\hat c=\nabla(\hat c\varphi)-\hat c\nabla\varphi$, an application of the first inequality in the choice of $C_5$ to $\hat c\varphi$ and $\hat c\nabla\varphi$ in place of $z$ and $F$ thus shows that for $t<T_{\max}$
 \[
  \|\varphi\nabla c\|_{L^4(\Omega)}
  \le\|\varphi\nabla\hat c\|_{L^4(\Omega)}+\|\nabla\check c\|_{L^4(\Omega)}
  \le C_5\|n\varphi\|_{L^{\frac43}(\Omega)}+(2C_5+1)C_6(\delta)+C_2C_3C_5M,
 \]
 where by the H\"older inequality and \eqref{mass}, for $t<T_{\max}$
 \[
  \|n\varphi\|_{L^{\frac43}(\Omega)}^4
  =\left(\int_\Omega n^{\frac23}\cdot\left(n^2\varphi^4\right)^{\frac13}dx\right)^3
  \le M^2\int_\Omega n^2\varphi^4dx.
 \]
 Therefore, \eqref{local-unweighted} results from \eqref{sa-local-density-square}, because
 \[
  \int_\Omega|\nabla c|^4\varphi^4dx
  \le8C_5^4M^2\int_\Omega n^2\varphi^4dx+8\left\{(2C_5+1)C_6(\delta)+C_2C_3C_5M\right\}^4,
  \quad\text{for all } t\in(0,T_{\max}).
 \]

 (ii) We first bound the integral of $c^{-3}|\nabla c|^2$ on small balls uniformly in their centers. To this end, we take $C_7>0$ from Lemma~\ref{lemma:cutoff} such that \eqref{cutoff-energy} holds with $C:=C_7$ for all $\delta\in(0,e^{-1})$, and given $\ell\in(0,e^{-1})$ we let $\psi(x):=\varphi_\ell(x-x_0)$ for $x\in\overline\Omega$, so that $\psi\equiv1$ in $\Omega\cap B_{\ell^2}(x_0)$. The cutoff estimates give
 \[
  \int_\Omega\psi^2dx\le C_7\ell^2,
  \quad
  \int_\Omega|\nabla\psi|^2dx\le\frac{C_7}{|\ln\ell|},
  \quad
  \int_\Omega|\nabla\psi^2|^2dx\le\frac{C_7}{|\ln\ell|}.
 \]
 Testing the second equation in \eqref{system} against $c^{-2}\psi^2$, we see that for $t<T_{\max}$
 \[
  2\int_\Omega\frac{|\nabla c|^2}{c^3}\psi^2dx+\int_\Omega\frac n{c^2}\psi^2dx
  =\int_\Omega\frac{\psi^2}c\,dx+\int_\Omega\frac{u\cdot\nabla c}{c^2}\psi^2dx+2\int_\Omega\frac\psi{c^2}\nabla c\cdot\nabla\psi\,dx,
 \]
 where since $\frac{u\cdot\nabla c}{c^2}=u\cdot\nabla(\frac1{c_*}-\frac1c)$ with $0\le\frac1{c_*}-\frac1c\le\frac1{c_*}$, an integration by parts and \eqref{sa-local-inputs} show that
 \[
  \int_\Omega\frac{u\cdot\nabla c}{c^2}\psi^2dx
  =-\int_\Omega\left(\frac1{c_*}-\frac1c\right)u\cdot\nabla\psi^2dx
  \le\frac{(C_3C_7)^{\frac12}}{c_*|\ln\ell|^{\frac12}},
 \]
 and where by Young's inequality,
 \[
  2\int_\Omega\frac\psi{c^2}\nabla c\cdot\nabla\psi\,dx
  \le\int_\Omega\frac{|\nabla c|^2}{c^3}\psi^2dx+\frac1{c_*}\int_\Omega|\nabla\psi|^2dx.
 \]
 As $\psi\equiv1$ in $\Omega\cap B_{\ell^2}(x_0)$, we thus infer that
 \begin{equation}\label{sa-local-capacity}
  \int_{\Omega\cap B_{\ell^2}(x_0)}\frac{|\nabla c|^2}{c^3}dx
  \le\omega(\ell):=\frac{C_7}{c_*}\left(\ell^2+\frac1{|\ln\ell|}\right)+\frac{(C_3C_7)^{\frac12}}{c_*|\ln\ell|^{\frac12}},
  \quad\text{for all } t\in(0,T_{\max})
 \end{equation}
 and all $\ell\in(0,e^{-1})$, where we note that $\omega(\ell)$ is independent of $S$, $x_0$ and $t$, that $\omega$ is nondecreasing on $(0,e^{-1})$, and that $\omega(\ell)\to0$ as $\ell\searrow0$.

 We next let
 \[
 Q(c):=2(c_*^{-1/2}-c^{-1/2}),
 \]
  so that
  \[
  0\le Q(c)\le2c_*^{-1/2}\quad\text{and}\quad \nabla Q(c)=c^{-\frac32}\nabla c,\quad\text{in } \Omega\times(0,T_{\max}),
  \]
   and observe that testing the second equation in \eqref{system} against $c^{-2}$ and $c^{-\frac12}$ shows that for $t<T_{\max}$
 \[
  2\int_\Omega\frac{|\nabla c|^2}{c^3}dx+\int_\Omega\frac n{c^2}dx=\int_\Omega\frac{dx}c
  \quad\text{and}\quad
  \frac12\int_\Omega\frac{|\nabla c|^2}{c^{3/2}}dx+\int_\Omega\frac n{c^{1/2}}dx=\int_\Omega c^{\frac12}dx.
 \]
Since $\int_\Omega c^{\frac12}dx\le(|\Omega|M)^{\frac12}$ by \eqref{mass}, this entails that for $t<T_{\max}$
 \begin{equation}\label{sa-local-primitive}
  \int_\Omega|\nabla Q(c)|^2dx\le\frac{|\Omega|}{2c_*}
  \quad\text{and}\quad
  \int_\Omega\frac{|\nabla c|^2}{c^{3/2}}dx\le2(|\Omega|M)^{\frac12}.
 \end{equation}
 Now, given $\delta\in(0,e^{-2})$, since $|\nabla Q(c)|^4=c^{-6}|\nabla c|^4$ and $\varphi\equiv0$ outside $B_\delta(x_0)$, the H\"older inequality shows that
 \begin{equation}\label{sa-local-weighted-hoelder}
  \int_\Omega\frac{|\nabla c|^4}{c^6}\varphi^4dx
  \le\|\nabla Q(c)\|_{L^2(\Omega\cap B_\delta(x_0))}\|\varphi^{\frac43}\nabla Q(c)\|_{L^6(\Omega)}^3,
  \quad\text{for all } t\in(0,T_{\max}).
 \end{equation}
 To estimate the last factor herein, we once more use known regularity properties of the Neumann problem, now along with the embedding $W^{2,\frac32}(\Omega)\hookrightarrow W^{1,6}(\Omega)$, to fix $C_8>0$ such that
 \[
  \|z\|_{W^{1,6}(\Omega)}\le C_8\|(1-\Delta)z\|_{L^{\frac32}(\Omega)}+C_8\|F\|_{W^{1,\frac32}(\Omega)},
 \]
 for all $z\in W^{2,\frac32}(\Omega)$ and $F\in W^{1,\frac32}(\Omega;\mathbb R^2)$ such that $\nabla z\cdot\nu=F\cdot\nu$ on $\partial\Omega$, and apply this to $Q(c)\varphi^{\frac43}$ and $Q(c)\nabla\varphi^{\frac43}$ in place of $z$ and $F$, noting that $\nabla(Q(c)\varphi^{\frac43})\cdot\nu=Q(c)\nabla\varphi^{\frac43}\cdot\nu$ on $\partial\Omega$ due to the boundary condition for $c$. As
 \[
  (1-\Delta)\left(Q(c)\varphi^{\frac43}\right)=Q(c)\varphi^{\frac43}-\varphi^{\frac43}\Delta Q(c)-2\nabla Q(c)\cdot\nabla\varphi^{\frac43}-Q(c)\Delta\varphi^{\frac43},
\]
\[
  \nabla\left(Q(c)\varphi^{\frac43}\right)=\varphi^{\frac43}\nabla Q(c)+Q(c)\nabla\varphi^{\frac43},
 \]
 and as \eqref{sa-local-primitive} and Lemma~\ref{lemma:cutoff} provide $C_9(\delta)>0$ such that for $t<T_{\max}$
 \[
  \|Q(c)\varphi^{\frac43}-2\nabla Q(c)\cdot\nabla\varphi^{\frac43}-Q(c)\Delta\varphi^{\frac43}\|_{L^{\frac32}(\Omega)}
  +\|Q(c)\nabla\varphi^{\frac43}\|_{W^{1,\frac32}(\Omega)}
  +\|Q(c)\nabla\varphi^{\frac43}\|_{L^6(\Omega)}
  \le C_9(\delta),
 \]
 we obtain that
 \begin{equation}\label{sa-local-weighted-elliptic}
  \|\varphi^{\frac43}\nabla Q(c)\|_{L^6(\Omega)}
  \le C_8\|\varphi^{\frac43}\Delta Q(c)\|_{L^{\frac32}(\Omega)}+(2C_8+1)C_9(\delta),
  \quad\text{for all } t\in(0,T_{\max}).
 \end{equation}
 Here, by the second equation in \eqref{system},
 \[
  \Delta Q(c)=\frac{\Delta c}{c^{3/2}}-\frac32\cdot\frac{|\nabla c|^2}{c^{5/2}}
  =u\cdot\nabla Q(c)+c^{-\frac12}-\frac n{c^{3/2}}-\frac32\cdot\frac{|\nabla c|^2}{c^{5/2}},
 \]
 where by the H\"older inequality, \eqref{sa-local-inputs}, \eqref{sa-local-primitive} and \eqref{mass},
 \[
  \|\varphi^{\frac43}u\cdot\nabla Q(c)\|_{L^{\frac32}(\Omega)}
  \le\|u\|_{L^6(\Omega)}\|\nabla Q(c)\|_{L^2(\Omega)}
  \le|\Omega|^{\frac1{24}}C_3\left(\frac{|\Omega|}{2c_*}\right)^{\frac12},
\]
\[
  \|\varphi^{\frac43}c^{-\frac12}\|_{L^{\frac32}(\Omega)}\le\frac{|\Omega|^{\frac23}}{c_*^{1/2}},
 \]
and
 \[
  \left\|\varphi^{\frac43}\frac n{c^{3/2}}\right\|_{L^{\frac32}(\Omega)}^3
  \le\int_\Omega\frac n{c^{9/2}}dx\cdot\int_\Omega n^2\varphi^4dx
  \le\frac M{c_*^{9/2}}\int_\Omega n^2\varphi^4dx
 \]
 as well as
 \[
  \left\|\varphi^{\frac43}\frac{|\nabla c|^2}{c^{5/2}}\right\|_{L^{\frac32}(\Omega)}^3
  \le\int_\Omega\frac{|\nabla c|^2}{c^{3/2}}dx\cdot\int_\Omega\frac{|\nabla c|^4}{c^6}\varphi^4dx
  \le2(|\Omega|M)^{\frac12}\int_\Omega\frac{|\nabla c|^4}{c^6}\varphi^4dx,
 \]
 for all $t\in(0,T_{\max})$. When inserted into \eqref{sa-local-weighted-elliptic}, these estimates show that with some $C_{10}>0$ and $C_{11}(\delta)>0$, for $t<T_{\max}$
 \[
  \|\varphi^{\frac43}\nabla Q(c)\|_{L^6(\Omega)}^3
  \le C_{10}\int_\Omega\frac{|\nabla c|^4}{c^6}\varphi^4dx+C_{10}\int_\Omega n^2\varphi^4dx+C_{11}(\delta).
 \]
 Since $\|\nabla Q(c)\|_{L^2(\Omega\cap B_\delta(x_0))}\le(\frac{|\Omega|}{2c_*})^{1/2}$ by \eqref{sa-local-primitive}, combining this with \eqref{sa-local-weighted-hoelder} and \eqref{sa-local-density-square} we find $C_{12}(\delta)>0$ such that
 \begin{align}\label{sa-local-weighted-combined}
  \int_\Omega\frac{|\nabla c|^4}{c^6}\varphi^4dx
  &\le C_{10}\|\nabla Q(c)\|_{L^2(\Omega\cap B_\delta(x_0))}\int_\Omega\frac{|\nabla c|^4}{c^6}\varphi^4dx\nonumber\\
  &\quad+2C_4C_{10}M\|\nabla Q(c)\|_{L^2(\Omega\cap B_\delta(x_0))}\int_\Omega\frac{|\nabla n|^2}n\varphi^4dx
  +C_{12}(\delta),
  \quad\text{for all } t\in(0,T_{\max}).
 \end{align}
 Now, given $\eta>0$, we use that $\omega$ is nondecreasing with $\omega(\ell)\to0$ as $\ell\searrow0$ to fix $\delta_\eta\in(0,e^{-2})$ such that
 \[
  \omega\left(\delta^{\frac12}\right)\le\min\left\{\frac1{4C_{10}^2},\,\frac{\eta^2}{16C_4^2C_{10}^2M^2}\right\},
  \quad\text{for all } \delta\in(0,\delta_\eta).
 \]
 As $\Omega\cap B_\delta(x_0)=\Omega\cap B_{\ell^2}(x_0)$ with $\ell:=\delta^{\frac12}\in(0,e^{-1})$, by \eqref{sa-local-capacity} we see that for any such $\delta$,
 \[
  \|\nabla Q(c)\|_{L^2(\Omega\cap B_\delta(x_0))}
  \le\omega^{\frac12}\left(\delta^{\frac12}\right)
  \le\min\left\{\frac1{2C_{10}},\,\frac\eta{4C_4C_{10}M}\right\},
  \quad\text{for all } t\in(0,T_{\max}),
 \]
 so that \eqref{sa-local-weighted-combined} turns into
 \[
  \int_\Omega\frac{|\nabla c|^4}{c^6}\varphi^4dx
  \le\frac12\int_\Omega\frac{|\nabla c|^4}{c^6}\varphi^4dx
  +\frac\eta2\int_\Omega\frac{|\nabla n|^2}n\varphi^4dx
  +C_{12}(\delta),
  \quad\text{for all } t\in(0,T_{\max}).
 \]
This establishes \eqref{local-weighted}, because neither $\delta_\eta$ nor $C_{12}(\delta)$ depend on $S$ or $x_0$.
\end{proof}

\subsection{A bound for \texorpdfstring{$\int_\Omega n\ln(1+n)\,dx$}{the entropy} via spatial localization}

We now use Lemma~\ref{sa-local-quartic} to estimate the chemotactic terms in the localized entropy identity for $n$.
\begin{lemma}\label{sa-local-entropy}
 There exists $C>0$ such that for each $S\in\mathcal S$,
 \begin{equation*}
  \int_\Omega n\ln(1+n)\,dx\le C,
  \quad\text{for all } t\in(0,T_{\max}),
 \end{equation*}
  \begin{equation}\label{sa-local-drift-average}
  \int_t^{t+\tau}\int_\Omega\left\{\frac{|\nabla n|^2}n+n^2+|S(x,n,c)\nabla c|^4\right\}\,dx\,d\sigma\le C,
  \quad\text{for all } t\in(0,T_{\max}-\tau),
 \end{equation}
 where $\tau=\min\{1,\frac12T_{\max}\}$.
\end{lemma}
\begin{proof}
 We first take $C_1>0$ and, for $\delta\in(0,e^{-1})$, $C_2(\delta)>0$ from Lemma~\ref{sa-local-quartic}(i), so that whenever $S\in\mathcal S$, $\delta\in(0,e^{-1})$ and $x_0\in\overline\Omega$, the function $\varphi$ from \eqref{sa-local-plateau} satisfies for $t<T_{\max}$
 \begin{equation}\label{sa-local-entropy-inputs}
  \int_\Omega n^2\varphi^4dx\le C_1 \int_\Omega\frac{|\nabla n|^2}n\varphi^4dx+C_2(\delta)
  \quad\text{and}\quad
  \int_\Omega|\nabla c|^4\varphi^4dx\le C_1 \int_\Omega\frac{|\nabla n|^2}n\varphi^4dx+C_2(\delta).
 \end{equation}
 We moreover let $C_3>0$ be as in Lemma~\ref{lemma:fluid}, for $\delta\in(0,e^{-1})$ we take $C_4(\delta)>0$ from Lemma~\ref{lemma:cutoff} such that $|\nabla\varphi|\le C_4(\delta)\varphi^{\frac12}$, and we fix $C_5>0$ such that for $z\ge 0$
 \[
  z|\ln z|^2+z^{\frac43}|\ln z|^{\frac43}+(z\ln z-z+1)\le C_5\left(1+z^{\frac32}\right)
  \quad\text{and}\quad
  |z\ln z-z|^{\frac87}\le C_5\left(1+z^2\right).
 \]
 Then, given $S\in\mathcal S$, $\delta\in(0,e^{-1})$ and $x_0\in\overline\Omega$, we compute for $t<T_{\max}$
 \begin{equation}\label{sa-local-entropy-identity}
  \begin{aligned}
  &\frac{d}{dt}\int_\Omega(n\ln n-n+1)\varphi^4dx+\int_\Omega\frac{|\nabla n|^2}n\varphi^4dx\\
  &\quad=-\int_\Omega\ln n\,\nabla n\cdot\nabla\varphi^4dx
  +\int_\Omega(n\ln n-n)\,u\cdot\nabla\varphi^4dx\\
  &\qquad+\int_\Omega\varphi^4(S\nabla c)\cdot\nabla n\,dx
  +\int_\Omega n\ln n\,(S\nabla c)\cdot\nabla\varphi^4dx.
  \end{aligned}
 \end{equation}
 Here, by Young's inequality, the Cauchy--Schwarz inequality and \eqref{mass},
 \begin{align*}
  -\int_\Omega\ln n\,\nabla n\cdot\nabla\varphi^4dx
  &\le\frac1{16}\int_\Omega\frac{|\nabla n|^2}n\varphi^4dx+64\int_\Omega n|\ln n|^2\varphi^2|\nabla\varphi|^2dx
  \\&\le\frac1{16}\int_\Omega\frac{|\nabla n|^2}n\varphi^4dx+64C_4^2(\delta)C_5\left\{|\Omega|+M^{\frac12}\left(\int_\Omega n^2\varphi^4dx\right)^{\frac12}\right\}
\end{align*}
 and, by the H\"older inequality,
 \begin{align*}
  \int_\Omega(n\ln n-n)\,u\cdot\nabla\varphi^4dx
  &\le4C_4(\delta)\|u\|_{L^8(\Omega)}\left(\int_\Omega|n\ln n-n|^{\frac87}\varphi^4dx\right)^{\frac78}
  \\&\le4C_3C_4(\delta)C_5^{\frac78}\left(|\Omega|+\int_\Omega n^2\varphi^4dx\right)^{\frac78}.
\end{align*}
To estimate the taxis-related integrals, given $\varepsilon>0$ we recall \eqref{split} and the inequality $c\ge c_*$ to see that $|S(x,n,c)|\le\chi'(c)\le\varepsilon+\Lambda(\varepsilon)c^{-\frac32}$. Abbreviating
 \[
  Z_1:=\int_\Omega|\nabla c|^4\varphi^4dx
  \quad\text{and}\quad
  Z_2:=\int_\Omega\frac{|\nabla c|^4}{c^6}\varphi^4dx,
 \]
 by the H\"older inequality and Young's inequality we can thus estimate
 \begin{align*}
  \int_\Omega\varphi^4(S\nabla c)\cdot\nabla n\,dx
  &\le \left( \int_\Omega\frac{|\nabla n|^2}n\varphi^4dx \right)^{\frac12}\left(\int_\Omega n^2\varphi^4dx\right)^{\frac14}\left\{\varepsilon Z_1^{\frac14}+\Lambda(\varepsilon)Z_2^{\frac14}\right\}\\
  &\le\frac1{16} \int_\Omega\frac{|\nabla n|^2}n\varphi^4dx+\frac1{16C_1}\int_\Omega n^2\varphi^4dx+512C_1\left\{\varepsilon^4Z_1+\Lambda(\varepsilon)^4Z_2\right\}
 \end{align*}
 and
 \begin{align*}
  \int_\Omega n\ln n\,(S\nabla c)\cdot\nabla\varphi^4dx
  &\le4\left(\int_\Omega n^{\frac43}|\ln n|^{\frac43}\varphi^{\frac83}|\nabla\varphi|^{\frac43}dx\right)^{\frac34}\left\{\varepsilon Z_1^{\frac14}+\Lambda(\varepsilon)Z_2^{\frac14}\right\}\\
  &\le6\int_\Omega n^{\frac43}|\ln n|^{\frac43}\varphi^{\frac83}|\nabla\varphi|^{\frac43}dx+\varepsilon^4Z_1+\Lambda(\varepsilon)^4Z_2\\
  &\le6C_4^{\frac43}(\delta)C_5\left\{|\Omega|+M^{\frac12}\left(\int_\Omega n^2\varphi^4dx\right)^{\frac12}\right\}+\varepsilon^4Z_1+\Lambda(\varepsilon)^4Z_2.
 \end{align*}
 Inserting these estimates into \eqref{sa-local-entropy-identity} and using \eqref{sa-local-entropy-inputs} along with Young's inequality, we find $C_6(\delta)>0$ such that for all $\varepsilon>0$,
 \begin{equation}\label{sa-local-before-absorption}
  \frac{d}{dt}\int_\Omega(n\ln n-n+1)\varphi^4dx+\frac12 \int_\Omega\frac{|\nabla n|^2}n\varphi^4dx
  \le C_7\left\{\varepsilon^4Z_1+\Lambda(\varepsilon)^4Z_2\right\}+C_6(\delta),
  \quad\text{for all } t\in(0,T_{\max})
 \end{equation}
 with $C_7:=512C_1+1$, where we note that neither $C_6(\delta)$ nor $C_7$ depends on $\varepsilon$, and that $C_7$ is moreover independent of $\delta$.

 We now fix
 \[
  \varepsilon:=\left(\frac1{8C_1C_7}\right)^{\frac14}
  \quad\text{and}\quad
  \eta:=\frac1{8C_7\left(1+\Lambda(\varepsilon)^4\right)},
 \]
 recalling that $\Lambda(\varepsilon)$ is finite by Lemma~\ref{lemma:signal-replacements}, and invoke Lemma~\ref{sa-local-quartic}(ii) to find $\delta_\eta\in(0,e^{-2})$ with the property that, with $\delta:=\frac12\delta_\eta$ fixed henceforth, for some $C_8>0$ we have
 \[
  Z_2\le\eta \int_\Omega\frac{|\nabla n|^2}n\varphi^4dx+C_8,
  \quad\text{for all } t\in(0,T_{\max}),
 \]
 whenever $S\in\mathcal S$ and $x_0\in\overline\Omega$. Since
 \[
 C_7\varepsilon^4Z_1\le\frac18 \int_\Omega\frac{|\nabla n|^2}n\varphi^4dx+\frac{C_2(\delta)}{8C_1}
 \]
  by \eqref{sa-local-entropy-inputs}, and since
  \[
  C_7\Lambda(\varepsilon)^4Z_2\le\frac18 \int_\Omega\frac{|\nabla n|^2}n\varphi^4dx+C_7\Lambda(\varepsilon)^4C_8,
  \]
   from \eqref{sa-local-before-absorption} we obtain $C_9>0$ such that
 \[
  \frac{d}{dt}\int_\Omega(n\ln n-n+1)\varphi^4dx+\frac14 \int_\Omega\frac{|\nabla n|^2}n\varphi^4dx\le C_9,
  \quad\text{for all } t\in(0,T_{\max}).
 \]
 As furthermore
 \[
 \int_\Omega(n\ln n-n+1)\varphi^4dx\le C_5\{|\Omega|+M^{\frac12}(\int_\Omega n^2\varphi^4dx)^{\frac12}\}\le\frac18 \int_\Omega\frac{|\nabla n|^2}n\varphi^4dx+C_{10}
 \]
  with some $C_{10}>0$ by \eqref{sa-local-entropy-inputs}, the nonnegative function
 \[
  y(t):=\int_\Omega\left(n(x,t)\ln n(x,t)-n(x,t)+1\right)\varphi^4(x)\,dx,
  \quad t\in[0,T_{\max}),
 \]
 belongs to $C^0([0,T_{\max}))\cap C^1((0,T_{\max}))$ and satisfies
 \begin{equation}\label{sa-local-entropy-inequality}
  y'(t)+y(t)+\frac18 \int_\Omega\frac{|\nabla n|^2}n\varphi^4dx\le C_9+C_{10},
  \quad\text{for all } t\in(0,T_{\max}).
 \end{equation}
 By an ODE comparison argument, this firstly entails that, since
 \[
 z\ln z-z+1\le1+\|n_0\|_{L^\infty(\Omega)}\ln(1+\|n_0\|_{L^\infty(\Omega)}),\quad\text{for all } z\in[0,\|n_0\|_{L^\infty(\Omega)}],
 \]
 we have
 \[
  y(t)\le\max\left\{y(0),\,C_9+C_{10}\right\}
  \le C_{11}:=|\Omega|\left(1+\|n_0\|_{L^\infty(\Omega)}\ln\left(1+\|n_0\|_{L^\infty(\Omega)}\right)\right)+C_9+C_{10},
 \]
 for all $t\in(0,T_{\max})$, whereupon an integration of \eqref{sa-local-entropy-inequality} over $(t,t+\tau)$ yields
 \[
  \int_t^{t+\tau}\int_\Omega\frac{|\nabla n|^2}n\varphi^4dx\,d\sigma\le8(C_9+C_{10}+C_{11}),
  \quad\text{for all } t\in(0,T_{\max}-\tau).
 \]

 Now since $\delta$ has been fixed, by compactness of $\overline\Omega$ we can pick $m\in\mathbb N$ and points $x_0^{(1)},\dots,x_0^{(m)}\in\overline\Omega$ such that $\overline\Omega\subset\bigcup_{i=1}^mB_{\delta^2}(x_0^{(i)})$, where $m$ and these points are independent of $S$. Writing $\varphi_i:=\varphi_\delta(\cdot-x_0^{(i)})$ for $i\in\{1,\dots,m\}$, we then have $\sum_{i=1}^m\varphi_i^4\ge1$ in $\overline\Omega$, so that since $n\ln(1+n)\le(n\ln n-n+1)+n$, the above estimates imply that
 \[
  \int_\Omega n\ln(1+n)\,dx
  \le\sum_{i=1}^m\int_\Omega(n\ln n-n+1)\varphi_i^4dx+M
  \le mC_{11}+M,
  \quad\text{for all } t\in(0,T_{\max})
 \]
 and
 \[
  \int_t^{t+\tau}\int_\Omega\frac{|\nabla n|^2}n\,dx\,d\sigma
  \le\sum_{i=1}^m\int_t^{t+\tau}\int_\Omega\frac{|\nabla n|^2}n\varphi_i^4dx\,d\sigma
  \le8m(C_9+C_{10}+C_{11}),
  \quad\text{for all } t\in(0,T_{\max}-\tau).
 \]
 Finally, since $|S(x,n,c)\nabla c|^4\le8\varepsilon^4|\nabla c|^4+8\Lambda(\varepsilon)^4c^{-6}|\nabla c|^4$, summing \eqref{sa-local-entropy-inputs} and the above estimate for $Z_2$ over $i\in\{1,\dots,m\}$ with $x_0:=x_0^{(i)}$, and integrating in time, shows that also $\int_t^{t+\tau}\int_\Omega\{n^2+|S(x,n,c)\nabla c|^4\}dxd\sigma$ is bounded from above by a constant independent of $S$ and $t$. This completes the proof.
\end{proof}

\subsection{\texorpdfstring{$L^\infty$}{L-infinity} estimates. Proof of Theorem~\ref{theorem:extension}}

We first obtain a uniform $L^2(\Omega)$ bound for $n$ from its time averages. This gives an $L^4(\Omega)$ bound for $S\nabla c$, which we use in the iteration below.

\begin{lemma}\label{lemma:closing}
 There exists $C>0$ such that for each $S\in\mathcal S$,
 \begin{equation}\label{sa-closing-uniform-bound}
  \|n(\cdot,t)\|_{L^\infty(\Omega)}+\|c(\cdot,t)\|_{W^{1,\infty}(\Omega)}+\|u(\cdot,t)\|_{L^\infty(\Omega)}+\|A^\alpha u(\cdot,t)\|_{L^2(\Omega)}\le C,
  \quad\text{for all } t\in(0,T_{\max}).
 \end{equation}
\end{lemma}
\begin{proof}
 Fix $S\in\mathcal S$ and take $C_1$ from Lemma~\ref{sa-local-entropy}. By Fatou's lemma, \eqref{sa-local-drift-average} also holds on $[0,\tau]$. Every interval $[t_1,t_2]\subset[0,T_{\max})$ of length at most one is covered by at most two such intervals of length $\tau$. Hence
 \begin{equation}\label{sa-closing-time-averages}
  \int_{t_1}^{t_2}\int_\Omega\left\{n^2+|S(x,n,c)\nabla c|^4\right\}\,dx\,d\sigma\le2C_1,
 \end{equation}
 for all $t_1\in[0,T_{\max})$ and $t_2\in(t_1,T_{\max})$ such that $t_2-t_1\le1$.

 We first derive a bound for $n$ in $L^2(\Omega)$. To this end, we test the first equation in \eqref{system} against $n$, and use Young's inequality to see that
 \[
  \frac{d}{dt}\int_\Omega n^2dx+\int_\Omega|\nabla n|^2dx\le\int_\Omega n^2|S\nabla c|^2dx.
 \]
 Here we invoke the Gagliardo--Nirenberg inequality to fix $C_2>0$ such that
 \[
 \|z\|_{L^4(\Omega)}^2\le C_2\|\nabla z\|_{L^2(\Omega)}\|z\|_{L^2(\Omega)}+C_2\|z\|_{L^2(\Omega)}^2,\quad\text{for all } z\in W^{1,2}(\Omega),
 \]
  and use the H\"older inequality and Young's inequality to estimate
 \[
  \int_\Omega n^2|S\nabla c|^2dx
  \le\|S\nabla c\|_{L^4(\Omega)}^2\|n\|_{L^4(\Omega)}^2
  \le\frac12\int_\Omega|\nabla n|^2dx+C_3\left(1+\|S\nabla c\|_{L^4(\Omega)}^4\right)\int_\Omega n^2dx,
 \]
 with $C_3:=C_2^2+C_2$. Therefore,
 \begin{equation}\label{sa-closing-L2}
  \frac{d}{dt}\int_\Omega n^2dx\le C_3\left(1+\|S\nabla c\|_{L^4(\Omega)}^4\right)\int_\Omega n^2dx,
  \quad\text{for all } t\in(0,T_{\max}).
 \end{equation}
 If $t\in[1,T_{\max})$, then \eqref{sa-closing-time-averages} provides $\hat t\in[t-1,t]$ such that $\int_\Omega n^2(x,\hat t)\,dx\le2C_1$, and an integration of \eqref{sa-closing-L2} along with another application of \eqref{sa-closing-time-averages} shows that
 \[
  \int_\Omega n^2(x,t)\,dx
  \le2C_1\exp\left\{C_3\int_{\hat t}^t\left(1+\|S\nabla c(\cdot,\sigma)\|_{L^4(\Omega)}^4\right)d\sigma\right\}
  \le2C_1e^{C_3(1+2C_1)},
 \]
 whereas for $t\in(0,\min\{1,T_{\max}\})$ we similarly obtain that
 \[
 \int_\Omega n^2(x,t)dx\le e^{C_3(1+2C_1)}\int_\Omega n_0^2dx.
 \]
  Consequently,
 \begin{equation}\label{sa-closing-density-two}
  \int_\Omega n^2dx\le C_4:=\max\left\{\int_\Omega n_0^2dx,\,2C_1\right\}e^{C_3(1+2C_1)},
  \quad\text{for all } t\in(0,T_{\max}).
 \end{equation}
 Next, denoting by $(1-\Delta_N)^{-1}$ the inverse of $1-\Delta$ under homogeneous Neumann boundary conditions, by known regularity properties of the Neumann problem and the embedding $W^{2,2}(\Omega)\hookrightarrow W^{1,4}(\Omega)$ we can fix $C_5>0$ such that
 \[
  \|(1-\Delta_N)^{-1}z\|_{W^{1,4}(\Omega)}\le C_5\|z\|_{L^2(\Omega)},
  \quad\text{for all } z\in L^2(\Omega),
\]
\[
  \|(1-\Delta_N)^{-1}\nabla\cdot F\|_{W^{1,4}(\Omega)}\le C_5\|F\|_{L^4(\Omega)}, \quad\text{for all } F\in C^1(\overline\Omega;\mathbb R^2) \text{ with } F\cdot\nu=0 \text{ on } \partial\Omega.
 \]
As $c=(1-\Delta_N)^{-1}n-(1-\Delta_N)^{-1}\nabla\cdot(uc)$ by the second equation in \eqref{system}, taking $C_6>0$ and $C_7>0$ from Lemma~\ref{lemma:frozen-signal} and Lemma~\ref{lemma:fluid} such that $\|c\|_{L^8(\Omega)}\le C_6M$ and $\|u\|_{L^8(\Omega)}\le C_7$ for all $t\in(0,T_{\max})$, by \eqref{sa-closing-density-two} we obtain that
 \[
  \|\nabla c\|_{L^4(\Omega)}\le C_5\left(C_4^{\frac12}+\|u\|_{L^8(\Omega)}\|c\|_{L^8(\Omega)}\right)\le C_8:=C_5\left(C_4^{\frac12}+C_6C_7M\right),
  \quad\text{for all } t\in(0,T_{\max}),
 \]
 and hence, by \eqref{signal-hyp} and \eqref{signal-inputs},
 \begin{equation}\label{sa-closing-drift}
  \|S(x,n,c)\nabla c\|_{L^4(\Omega)}\le C_9:=C_8\sup_{s\ge c_*}\chi'(s),
  \quad\text{for all } t\in(0,T_{\max}).
 \end{equation}
 Now, for $p\ge2$, testing the first equation in \eqref{system} against $pn^{p-1}$ shows that
 \begin{align*}
  \frac{d}{dt}\int_\Omega n^pdx+\frac{4(p-1)}p\int_\Omega|\nabla n^{\frac p2}|^2dx
  &=2(p-1)\int_\Omega n^{\frac p2}(S\nabla c)\cdot\nabla n^{\frac p2}\,dx\\
  &\le\frac{2(p-1)}p\int_\Omega|\nabla n^{\frac p2}|^2dx+\frac{p(p-1)}2C_9^2\|n^{\frac p2}\|_{L^4(\Omega)}^2,
 \end{align*}
 where we have used Young's inequality, the H\"older inequality and \eqref{sa-closing-drift}. Since $\frac{2(p-1)}p\ge1$, and since the Gagliardo--Nirenberg inequality and a Poincar\'e-type inequality provide $C_{10}\ge1$ such that
 \[
  \|z\|_{L^4(\Omega)}^2\le C_{10}\|\nabla z\|_{L^2(\Omega)}^{\frac32}\|z\|_{L^1(\Omega)}^{\frac12}+C_{10}\|z\|_{L^1(\Omega)}^2
  \quad\text{and}\quad
  \|z\|_{L^2(\Omega)}^2\le C_{10}\|\nabla z\|_{L^2(\Omega)}^2+C_{10}\|z\|_{L^1(\Omega)}^2,
 \]
 for all $z\in W^{1,2}(\Omega)$, by Young's inequality we infer the existence of $C_{11}\ge1$ such that
 \begin{equation}\label{sa-closing-iteration}
  \frac{d}{dt}\int_\Omega n^pdx+\frac1{2C_{10}}\int_\Omega n^pdx
  \le C_{11}p^8\left(\int_\Omega n^{\frac p2}dx\right)^2,
  \quad\text{for all } t\in(0,T_{\max}) \text{ and } p\ge2.
 \end{equation}
For $p=2^j$, $j\ge2$, integration of \eqref{sa-closing-iteration} bounds $\|n(\cdot,t)\|_{L^p(\Omega)}$ by the larger of $\|n_0\|_{L^p(\Omega)}$ and
 $(2C_{10}C_{11}2^{8j})^{1/2^j}\sup_{0<s<t}\|n(\cdot,s)\|_{L^{p/2}(\Omega)}$.
 The initial norms are bounded by $\max\{1,|\Omega|\}\|n_0\|_{L^\infty(\Omega)}$. Starting from \eqref{sa-closing-density-two} and using $\sum_{j=2}^\infty 2^{-j}=1/2$ and $\sum_{j=2}^\infty j2^{-j}=3/2$, we obtain
 \begin{equation}\label{sa-closing-density-infinity}
  \|n(\cdot,t)\|_{L^\infty(\Omega)}\le C_{12}:=2^{12}(2C_{10}C_{11})^{\frac12}\max\left\{C_4^{\frac12},\,\max\{1,|\Omega|\}\|n_0\|_{L^\infty(\Omega)}\right\},
   \end{equation}
for all $t\in(0,T_{\max})$.
 We next take $C_{13}>0$ from Lemma~\ref{lemma:fluid}, so that, by the same covering argument,
 \[
  \int_\Omega|u|^2dx\le C_{13},
  \quad\text{for all } t\in(0,T_{\max})
  \quad\text{and}\quad
  \int_{t_1}^{t_2}\int_\Omega|\nabla u|^2dx\,d\sigma\le2C_{13},
 \]
 for all $t_1\in[0,T_{\max})$ and $t_2\in(t_1,T_{\max})$ with $t_2-t_1\le1$. Applying $\mathcal P$ to the third equation in \eqref{system} and testing the result against $Au$, by the Cauchy--Schwarz inequality we see that
 \[
  \frac12\frac{d}{dt}\int_\Omega|\nabla u|^2dx+\int_\Omega|Au|^2dx
  \le\|u\|_{L^\infty(\Omega)}\|\nabla u\|_{L^2(\Omega)}\|Au\|_{L^2(\Omega)}+\|\nabla\Phi\|_{L^\infty(\Omega)}\|n\|_{L^2(\Omega)}\|Au\|_{L^2(\Omega)},
 \]
 for all $t\in(0,T_{\max})$. Here, by the Gagliardo--Nirenberg inequality and elliptic regularity of the Stokes operator, we can fix $C_{14}>0$ such that $\|z\|_{L^\infty(\Omega)}^2\le C_{14}\|z\|_{L^2(\Omega)}\|Az\|_{L^2(\Omega)}$ for all $z\in D(A)$, so that by Young's inequality and \eqref{sa-closing-density-two},
 \[
  \frac{d}{dt}\int_\Omega|\nabla u|^2dx
  \le C_{15}\int_\Omega|\nabla u|^2dx\cdot\int_\Omega|\nabla u|^2dx+C_{15},
  \quad\text{for all } t\in(0,T_{\max})
 \]
 with some $C_{15}>0$. By an argument similar to that leading to \eqref{sa-closing-density-two}, now relying on the above bound for the integrals of $\int_\Omega|\nabla u|^2dx$ over time intervals of length at most one, we infer the existence of $C_{16}>0$ such that
 \begin{equation}\label{sa-closing-gradient-u}
  \int_\Omega|\nabla u|^2dx\le C_{16},
  \quad\text{for all } t\in(0,T_{\max}).
 \end{equation}
 To finally estimate $A^\alpha u$, we let $\lambda_1>0$ denote the smallest eigenvalue of $A$, and use well-known smoothing properties of the Stokes semigroup as well as embedding and interpolation properties of the domains of fractional powers of $A$ to fix $C_{17}\ge1$ such that
 \[
  \|A^\alpha e^{-\sigma A}z\|_{L^2(\Omega)}\le C_{17}\sigma^{-\alpha}e^{-\frac{\lambda_1}2\sigma}\|z\|_{L^2(\Omega)},
  \quad\text{for all } \sigma>0 \text{ and } z\in L^2_\sigma(\Omega),
 \]
 and that
 \[
  \|z\|_{L^\infty(\Omega)}\le C_{17}\|z\|_{L^2(\Omega)}^{1-q}\|A^\alpha z\|_{L^2(\Omega)}^q,\quad q:=\frac12\left(1+\frac1{2\alpha}\right)\in \left( \frac1{2\alpha},1\right),
  \quad\text{for all } z\in D(A^\alpha).
 \]
 Given $t_\star\in(0,T_{\max})$, we denote
 \[
 Y:=\sup_{t\in(0,t_\star)}\|A^\alpha u(\cdot,t)\|_{L^2(\Omega)}.
 \]
 Representing $u$ by means of the variation-of-constants formula, from \eqref{sa-closing-density-two}, \eqref{sa-closing-gradient-u} and the above estimates we infer that
 \begin{align*}
  \|A^\alpha u(\cdot,t)\|_{L^2(\Omega)}
  &\le\|A^\alpha u_0\|_{L^2(\Omega)}
  +C_{17}\int_0^t(t-\sigma)^{-\alpha}e^{-\frac{\lambda_1}2(t-\sigma)}\|u(\cdot,\sigma)\|_{L^\infty(\Omega)}\|\nabla u(\cdot,\sigma)\|_{L^2(\Omega)}\,d\sigma\\
  &\quad+C_{17}\|\nabla\Phi\|_{L^\infty(\Omega)}\int_0^t(t-\sigma)^{-\alpha}e^{-\frac{\lambda_1}2(t-\sigma)}\|n(\cdot,\sigma)\|_{L^2(\Omega)}\,d\sigma\\
  &\le\|A^\alpha u_0\|_{L^2(\Omega)}
  +C_{18}\left\{C_{13}^{\frac{1-q}2}C_{16}^{\frac12}Y^q+\|\nabla\Phi\|_{L^\infty(\Omega)}C_4^{\frac12}\right\},
  \quad\text{for all } t\in(0,t_\star)
 \end{align*}
 with $C_{18}:=C_{17}^2\int_0^\infty\sigma^{-\alpha}e^{-\frac{\lambda_1}2\sigma}d\sigma$, which is finite since $\alpha<1$. Hence, with some $C_{19}>0$,
 \[
 Y\le C_{19}(1+Y^q).
 \]
Since $q<1$, we obtain that $Y\le C_{20}:=\max\{1,(2C_{19})^{\frac1{1-q}}\}$. As $t_\star\in(0,T_{\max})$ is arbitrary,
 \[
  \|A^\alpha u(\cdot,t)\|_{L^2(\Omega)}\le C_{20},
\quad
  \|u(\cdot,t)\|_{L^\infty(\Omega)}\le C_{21}:=C_{17}C_{13}^{\frac{1-q}2}C_{20}^q,
  \quad\text{for all } t\in(0,T_{\max}).
 \]
 Finally, since $(1-\Delta)c=n-u\cdot\nabla c$ in $\Omega\times(0,T_{\max})$ with $\nabla c\cdot\nu=0$ on $\partial\Omega\times(0,T_{\max})$, elliptic regularity gives $C_{22}>0$ such that, for all $t\in(0,T_{\max})$,
 \[
  \|c\|_{W^{2,4}(\Omega)}\le C_{22}\left(\|n\|_{L^4(\Omega)}+\|u\|_{L^\infty(\Omega)}\|\nabla c\|_{L^4(\Omega)}\right)
  \le C_{22}\left(|\Omega|^{\frac14}C_{12}+C_{21}C_8\right),
 \]
 so that the embedding $W^{2,4}(\Omega)\hookrightarrow W^{1,\infty}(\Omega)$ along with \eqref{sa-closing-density-infinity} and the above bounds for $u$ and $A^\alpha u$ yields \eqref{sa-closing-uniform-bound}, because all constants appearing in this proof are independent of $S\in\mathcal S$.
\end{proof}

We are ready to show our main result by combining Lemma~\ref{lemma:closing} with a suitable cut-off procedure.

\begin{proof}[Proof of Theorem~\ref{theorem:extension}]
To apply Lemma~\ref{lemma:local}, we cut off $S$ at small signal levels. We fix $\theta\in C^\infty([0,\infty))$ such that $0\le\theta\le1$,
 \begin{equation}\label{signal-cutoffs}
  \theta\equiv0, \quad\text{in } \left[0,\frac{c_*}4\right]
  \quad\text{and}\quad
  \theta\equiv1, \quad\text{in } \left[\frac{c_*}2,\infty\right),
 \end{equation}
 and let
 \[
 \widetilde S(x,\rho,s):=\theta(s)S(x,\rho,s),\quad\text{for } (x,\rho,s)\in\overline\Omega\times[0,\infty)\times(0,\infty),
 \]
 \[
 \widetilde S(x,\rho,0):=0, \quad\text{for } (x,\rho)\in\overline\Omega\times[0,\infty).
 \]
  Since $\widetilde S$ vanishes for $s\le\frac{c_*}4$, \eqref{S-reg} ensures that $\widetilde S$ satisfies \eqref{S-class}, and since $|\widetilde S(x,\rho,s)|\le|S(x,\rho,s)|\le\chi'(s)$ for all $x\in\overline\Omega$, $\rho\ge0$ and $s>0$ by \eqref{signal-hyp}, we conclude that $\widetilde S\in\mathcal S$.

 We therefore let $(n,c,u,P)$ and $T_{\max}$ denote the solution of \eqref{system}, with $S$ replaced by $\widetilde S$, and its maximal existence time as provided by Lemma~\ref{lemma:local}. Then Lemma~\ref{lemma:closing} yields $C_1>0$ such that
 \begin{equation}\label{sa-uniform-cutoff-bound}
  \|n(\cdot,t)\|_{L^\infty(\Omega)}
  +\|c(\cdot,t)\|_{W^{1,\infty}(\Omega)}
  +\|u(\cdot,t)\|_{L^\infty(\Omega)}
  \le C_1,
  \quad\text{for all } t\in(0,T_{\max}),
 \end{equation}
 so that \eqref{sa-continuation} ensures that $T_{\max}=\infty$. Since moreover $c\ge c_*$ in $\overline\Omega\times(0,\infty)$ by Lemma~\ref{lemma:frozen-signal}, \eqref{signal-cutoffs} guarantees that $\theta(c)\equiv1$ and hence $\widetilde S(x,n,c)=S(x,n,c)$ in $\overline\Omega\times(0,\infty)$. Consequently, $(n,c,u,P)$ solves \eqref{system} with the original tensor $S$, has all the properties listed in Theorem~\ref{theorem:extension}, and satisfies \eqref{main-bound} due to \eqref{sa-uniform-cutoff-bound}.

 To verify uniqueness, we suppose that $(\bar n,\bar c,\bar u,\bar P)$ is another quadruple of functions having the properties listed in Theorem~\ref{theorem:extension}. Replacing $\bar P$ by $\bar P-\fint_\Omega\bar P\,dx$, which does not affect \eqref{system}, we may assume that $\int_\Omega\bar P(x,t)\,dx=0$ for all $t>0$. Integrating the first equation in \eqref{system} shows that $\int_\Omega\bar n(x,t)dx=M$ for all $t>0$, so that Lemma~\ref{lemma:frozen-signal} warrants that $\bar c\ge c_*$, and hence $\widetilde S(x,\bar n,\bar c)=S(x,\bar n,\bar c)$, in $\overline\Omega\times(0,\infty)$. Thus, both $(n,c,u,P)$ and $(\bar n,\bar c,\bar u,\bar P)$ solve \eqref{system} with $S$ replaced by $\widetilde S$ in $\Omega\times(0,\infty)$, whence these quadruples coincide by the uniqueness statement in Lemma~\ref{lemma:local}.
\end{proof}

\section*{Acknowledgements}
During the course of this research, the authors used ChatGPT (OpenAI) to assist in checking intermediate computations
and in developing certain key estimates in the proof of the
uniform-in-time positive lower bound for the signal concentration $c$
(Lemma~\ref{lemma:frozen-signal}). All suggestions were critically
examined, and the final mathematical arguments were independently
verified by the authors, who take full responsibility for the results
and the content of this manuscript.

\end{document}